\documentclass[12pt]{amsart}%
\usepackage{indentfirst,latexsym,bm,amsmath,amsthm,amssymb}
\usepackage{amsfonts,array,graphicx}
\IfFileExists{upgreek.sty}{\usepackage{upgreek}}{}
\usepackage{url}
\IfFileExists{lineno.sty}{\usepackage{lineno}}{}
\usepackage[colorlinks,linkcolor=black,citecolor=black,urlcolor=black]{hyperref}
\providecommand{\U}[1]{\protect\rule{.1in}{.1in}}
\theoremstyle{remark}
\numberwithin{equation}{section}
\newtheorem{theorem}{Theorem}[section]
\newtheorem*{theorem*}{Theorem}

\newtheorem{lemma}{Lemma}[section]
\newtheorem*{lemma*}{Lemma}
\newtheorem{corollary}{Corollary}[section]
\newtheorem{remark}{Remark}[section]
\newtheorem{proposition}{Proposition}[section]
\newtheorem{definition}{Definition}[section]
\newtheorem{example}{Example}[section]
\newtheorem{conjecture}{Conjecture}[section]
\newcommand{\func}[1]{\operatorname{#1}}
\providecommand{\R}{\mathbb{R}}
\providecommand{\C}{\mathbb{C}}
\providecommand{\Per}{\operatorname{Per}}
\renewcommand\baselinestretch{1.5}
\ifx\pdfoutput\relax\let\pdfoutput=\undefined\fi
\newcount\msipdfoutput
\ifx\pdfoutput\undefined\else
\ifcase\pdfoutput\else
\ifx\paperwidth\undefined\else
\ifdim\paperheight=0pt\relax\else\pdfpageheight\paperheight\fi
\ifdim\paperwidth=0pt\relax\else\pdfpagewidth\paperwidth\fi
\fi\fi\fi
\begin{document}
\title[Reeb Development and Sasaki Graph Uniformization]{Reeb Development
and Sasaki Graph Uniformization: A Survey}
\author[Chang]{$^{\ast}$Shu-Cheng Chang}
\address{Shanghai Institute for Mathematics and Interdisciplinary Sciences,
Shanghai 200433, China}
\email{scchang@math.ntu.edu.tw}
\author[Han]{$^{\dag}$Yingbo Han}
\address{School of Mathematics and Statistics, Xinyang Normal University,
Xinyang 464000, Henan, China}
\email{yingbohan@163.com}
\author[Qiu]{$^{\ast\ast}$Hongbing Qiu}
\address{School of Mathematics and Statistics, Wuhan University, Wuhan
430072, China}
\email{hbqiu@whu.edu.cn}
\author[Tie]{Jingzhi Tie}
\address{Department of Mathematics, University of Georgia, Athens, GA
30602-7403, U.S.A.}
\email{jtie@uga.edu}
\author[Yau]{$^{\ddag}$Stephen S.-T. Yau}
\address{Department of Mathematical Sciences, Tsinghua University, Beijing
100084, China}
\email{yau@uic.edu}
\thanks{$^{\ast}$Shu-Cheng Chang was supported in part by the Startup Foundation for
Advanced Talents of the Shanghai Institute for Mathematics and
Interdisciplinary Sciences (No.~2302-SRFP-2024-0049).
$^{\dag}$Yingbo Han was partially supported by NSFC (No.~12571056).
$^{\ast\ast}$Hongbing Qiu was partially supported by NSFC (No.~12471050).
$^{\ddag}$Stephen S.-T. Yau was supported by the Tsinghua University Education
Foundation.}

\begin{abstract}
This survey explains the results and proof methods of the paper \emph{Reeb
Development and Sasaki Graph Uniformization} by Chang, Han, Qiu, Tie, and
Yau, which concerns a Sasakian analogue of Yau's uniformization conjecture.
Let $M^{2n+1}$ be a complete, simply connected, noncompact Sasakian manifold
with strictly positive transverse holomorphic bisectional curvature. The
first main theorem shows that the Reeb flow generates a free and proper
action of $\mathbb{R}$ whose quotient is a complete, simply connected,
noncompact K\"{a}hler manifold with strictly positive holomorphic
bisectional curvature and exact K\"{a}hler form. The second shows that $M$
is a strict Sasaki graph over $\mathbb{C}^{n}$. It is identified with $%
\mathbb{C}^{n}\times \mathbb{R}$ carrying the contact form $dt+2d^{c}\Phi $
and the transported Sasakian metric, where $\Phi $ is strictly
plurisubharmonic and $dd^{c}\Phi $ is a complete K\"{a}hler form. The same
construction shows that a complete, simply connected, noncompact K\"{a}hler
manifold with strictly positive holomorphic bisectional curvature and exact K%
\"{a}hler form is biholomorphic to $\mathbb{C}^{n}$. This last statement is
a special case of the full uniformization theorem claimed in OpenAI's
September 2026 preprint, whose analytic and dynamical method is adapted in
the paper surveyed here. The principal new result is the global development
of the Reeb flow. Neither that preprint nor the paper surveyed here has yet
completed independent external refereeing.
\end{abstract}

\maketitle
\clearpage
\begingroup
\renewcommand\baselinestretch{1.20}\normalsize
\tableofcontents
\par
\endgroup
\clearpage

\section{Introduction}

\label{survey:introduction}

Yau's uniformization conjecture \cite{Yau1982} for complete noncompact K\"{a}%
hler manifolds states the following.

\begin{conjecture}
\label{conj} If $M$ is a complete noncompact $m$-dimensional K\"{a}hler
manifold with positive holomorphic bisectional curvature, then $M$ is
biholomorphic to the standard $m$-dimensional complex Euclidean space $%
\mathbb{C}^{m}$.
\end{conjecture}

The conjecture concerns the complex structure only, not the metric. In
September 2026 the preprint \cite{OpenAI2026} announced a proof in full
generality: its Theorem~1.1 asserts the conclusion for every connected
noncompact complex manifold that admits a complete K\"{a}hler metric with
strictly positive holomorphic bisectional curvature, with no topological,
exactness, or growth hypothesis. Its relation to the results surveyed here,
and the verification status of both works, are described in Section~\ref%
{survey:attribution}.

Two broad methods occur in the history of the K\"{a}hler problem. One
constructs holomorphic functions and potentials with quantitative growth
control. The Poincar\'{e}--Lelong work of Mok, Siu, and Yau \cite{MokSiuYau}
is a foundational example. Greene and Wu \cite{GreeneWu1976} showed that
positive sectional curvature yields a smooth strictly convex exhaustion, and
hence Steinness. Mok \cite{Mok1984} obtained an affine-algebraic embedding
under positive bisectional curvature, maximal volume growth, and quadratic
decay of the scalar curvature. Chen and Zhu \cite{ChenZhu2005} proved
intrinsic volume growth and average curvature estimates, and Ni and Tam \cite%
{NiTam2003} developed the heat deformation of plurisubharmonic functions
under nonnegative bisectional curvature.

The other method uses geometric flow to construct and organize holomorphic
charts. Shi's work \cite{Shi1997} developed this direction, which was
continued by Chen, Tang, and Zhu \cite{ChenTangZhu}, while differential
Harnack estimates such as Cao's \cite{Cao1992} provide central curvature
control. Chau and Tam \cite{ChauTam} proved uniformization under bounded
nonnegative bisectional curvature and maximal volume growth.

Liu proved biholomorphic uniformization under nonnegative holomorphic
bisectional curvature and maximal volume growth, without an upper curvature
bound \cite{LiuUniformization}. Lee and Tam \cite{LeeTam} later obtained the
same conclusion by smoothing the metric with a Chern--Ricci flow and
applying the bounded-curvature theorem. For complete noncompact K\"{a}hler
surfaces with positive sectional curvature, Datar, Pingali, and Seshadri 
\cite[Theorem~1]{DatarPingaliSeshadri} proved uniformization without a
growth condition. Ni and Tam's method for the Poincar\'{e}--Lelong equation
uses the Hodge--Laplace heat equation on closed $(1,1)$-forms \cite{NiTamPL}%
. This is one of the analytic antecedents of the basic closed-current
construction in \cite{ChangHanQiuTieYau2026}.

In the Sasakian setting, Chang, Han, Li, and Lin \cite{CHLL} study
polynomial-growth CR-holomorphic functions under curvature and volume
assumptions and formulate a CR uniformization problem with the standard
Heisenberg group as the model. The results surveyed here assume simple
connectivity and strict positivity in every CR dimension, but no volume
growth condition, and their conclusion preserves the original contact form
and Sasakian metric.

Let $(M^{2n+1},\eta ,\xi ,J,g)$ be a complete connected Sasakian manifold.
Before stating a Sasakian analogue of Yau's conjecture, we give a simply
connected, complete Sasakian graph with nonflat base metric and strictly
positive transverse curvature.

\begin{example}
\label{intro:cigar} For $n=1$ and $z=x+iy$, set $r=|z|$ and 
\begin{equation*}
Q(u)=\frac{1}{2}\int_{0}^{u}\frac{\log (1+a)}{a}\,da,\qquad \Phi
(z)=Q(|z|^{2}).
\end{equation*}%
The integrand extends smoothly at $a=0$. Direct differentiation gives 
\begin{equation*}
\Phi _{z\bar{z}}=(uQ^{\prime }(u))^{\prime }\big|_{u=|z|^{2}}=\frac{1}{%
2(1+|z|^{2})},\qquad h_{\Phi }=\frac{dx^{2}+dy^{2}}{1+r^{2}}.
\end{equation*}%
Along a radial ray, distance from the origin is 
\begin{equation*}
\int_{0}^{r}\frac{d\varsigma }{\sqrt{1+\varsigma ^{2}}}=\func{arsinh}%
r\longrightarrow \infty .
\end{equation*}%
Every escaping curve has at least this radial length, so the metric is
complete. Writing $h_{\Phi }=e^{2f}(dx^{2}+dy^{2})$ with $f=-\frac{1}{2}\log
(1+r^{2})$ gives 
\begin{equation*}
K=-e^{-2f}\Delta _{\mathrm{eucl}}f=\frac{2}{1+r^{2}}>0.
\end{equation*}%
The contact form is 
\begin{equation}
\eta =dt+\log (1+r^{2})\,d\theta =dt+\frac{\log (1+x^{2}+y^{2})}{x^{2}+y^{2}}%
(x\,dy-y\,dx).  \label{survey:cigar-contact}
\end{equation}%
The second expression shows smoothness at the origin. By Proposition~\ref%
{survey:contactization}, $h_{\Phi }+\eta ^{2}$ is complete on%
\begin{equation*}
\mathbb{C}\times \mathbb{R}
\end{equation*}%
and has positive transverse curvature. This simply connected example
satisfies the hypotheses of Theorems~\ref{survey:main-development} and~\ref%
{survey:main-graph}, and its base metric $h_{\Phi }$ is not flat. Hence it
is not strictly pseudohermitian-isometric to the standard Heisenberg group.
\end{example}

In fact, one can regard the standard Heisenberg group 
\begin{equation*}
\mathbb{H}_{n}=\mathbb{C}^{n}\times \mathbb{R}
\end{equation*}%
of dimension $2n+1$ as the standard contact Euclidean space $(\mathbb{C}%
^{n}\times \mathbb{R},\eta _{\mathrm{can}},J_{0},\xi ,g_{\mathrm{can}})$
with coordinates $(z^{1},\ldots ,z^{n},t)$, $z^{\alpha }=x^{\alpha }+\sqrt{-1%
}y^{\alpha }$, and 
\begin{equation}
\eta _{\mathrm{can}}=\mathrm{d}t+\sum_{\alpha =1}^{n}(x^{\alpha }\mathrm{d}%
y^{\alpha }-y^{\alpha }\mathrm{d}x^{\alpha }),\qquad g_{\mathrm{can}%
}=\sum_{\alpha =1}^{n}\bigl((\mathrm{d}x^{\alpha })^{2}+(\mathrm{d}y^{\alpha
})^{2}\bigr)+\eta _{\mathrm{can}}^{2}.  \label{heisenberg}
\end{equation}%
Here $J_{0}$ is the horizontal lift of the standard complex structure of $%
\mathbb{C}^{n}$.

The formulation in \cite{CHLL} takes the Heisenberg group as the model.
Example~\ref{intro:cigar} shows that no strict pseudohermitian isometry with
that model can be expected in general, since the transverse metric need not
be flat. We therefore use the following Sasakian analogue of Yau's
conjecture, in which the model carries a transported K\"{a}hler metric.

\begin{conjecture}
\label{conj5} Let $M$ be a complete, simply connected, noncompact Sasakian $%
(2n+1)$-manifold with strictly positive transverse holomorphic bisectional
curvature. Then there are a complete K\"{a}hler metric $h$ on $\mathbb{C}%
^{n} $, a real one-form $\beta $ with $\mathrm{d}\beta =2\omega _{h}$, and a
strict pseudohermitian isometry 
\begin{equation}
(M,\eta ,J,g)\simeq (\mathbb{C}^{n}\times \mathbb{R},\mathrm{d}v+\beta
,J_{\beta },h+(\mathrm{d}v+\beta )^{2}),  \label{cover-transport-model}
\end{equation}%
where $J_{\beta }$ is the horizontal lift of the standard complex structure
of $\mathbb{C}^{n}$.
\end{conjecture}

Theorem~\ref{survey:main-graph} below, which is Theorem~1.2 of \cite%
{ChangHanQiuTieYau2026}, asserts this statement, and in addition brings $%
\beta $ to the form $2d^{c}\Phi $.

\subsection{Three global questions}

The local geometry of a Sasakian manifold is transverse K\"{a}hler geometry.
This local observation is the starting point of a uniformization problem,
but it is not yet a reduction to a theorem about complete K\"{a}hler
manifolds. The trajectories of the Reeb field can have nontrivial global
dynamics, and their space of orbits need not initially be a smooth Hausdorff
manifold. Even when a global K\"{a}hler base is available and its complex
structure is identified, the contact form still carries information that
must be recovered.

The purpose of this survey is to explain these issues through \emph{Reeb
Development and Sasaki Graph Uniformization} by Shu-Cheng Chang, Yingbo Han,
Hongbing Qiu, Jingzhi Tie, and Stephen S.-T. Yau \cite{ChangHanQiuTieYau2026}%
. The exposition is organized by the logical tasks in the proof: 
\begin{equation*}
\begin{gathered} \text{local transverse geometry} \ \longrightarrow\ \text{a
complete global K\"ahler base},\\ \text{the developed base} \
\longrightarrow\ \text{global holomorphic coordinates},\\ \text{the contact
primitive} \ \longrightarrow\ \text{a strict Sasaki graph}. \end{gathered}
\end{equation*}%
The three arrows are \emph{Reeb development}, a K\"{a}hler uniformization
argument, and a global $\bar{\partial}$ calculation followed by a change of
fiber coordinate.

We first describe the geometric core of development. If the Reeb flow has
compact closure, a transverse Ricci flow with a global relative potential
assigns an affine function of time to a finite collection of filled orbit
periods \cite[Lemma 8.1]{ChangHanQiuTieYau2026}. The Harnack inequality \cite%
[Lemma 7.6]{ChangHanQiuTieYau2026} makes the same periods tend to zero.
Their nonzero initial value rules out compact closure. The contradiction
itself involves only finitely many period integrals.

The proof in \cite{ChangHanQiuTieYau2026} combines the localized transverse K%
\"{a}hler--Ricci flow \cite[Theorem~4.6 and Corollary~4.7]%
{ChangHanQiuTieYau2026}, closed-area compactness of holomorphic discs on the
smooth complex cone and its cotangent bundle \cite[Theorem~6.6]%
{ChangHanQiuTieYau2026}, joint cotangent positivity \cite[Theorem~7.5]%
{ChangHanQiuTieYau2026}, compact-set contraction \cite[Lemma~8.3]%
{ChangHanQiuTieYau2026}, shrinking holomorphic charts \cite[Proposition~9.6]%
{ChangHanQiuTieYau2026}, and polynomial dynamics \cite[Proposition~9.7]%
{ChangHanQiuTieYau2026}. We state the three results \cite[Theorem~6.6,
Theorem~7.5, and Proposition~9.7]{ChangHanQiuTieYau2026} as Theorems~\ref%
{ana:closed-area} and~\ref{ana:joint-positivity-thm} and Proposition~\ref%
{coord:models}, each followed by an outline of its proof. The additional
geometric work includes constructing the theory before a global quotient is
available, controlling discs near the cone apex, excluding compact Reeb
closure, and reconstructing the original contact form.

\subsection{Attribution, verification status, and the meaning of a survey
proof}

\label{survey:attribution}

\emph{Verification status.} As stated in \cite[Section~1.1]%
{ChangHanQiuTieYau2026}, neither the preprint \cite{OpenAI2026} nor the
paper \cite{ChangHanQiuTieYau2026} has yet completed independent external
refereeing. The theorems quoted below are the theorems of \cite%
{ChangHanQiuTieYau2026}, and their validity rests on the complete arguments
given there. In particular, Theorems~\ref{ana:closed-area} and~\ref%
{ana:joint-positivity-thm} and Proposition~\ref{coord:models} are only
outlined in this survey.

\emph{Relation to the preprint \cite{OpenAI2026}.} Theorem~1.1 of \cite%
{OpenAI2026} claims Conjecture~\ref{conj} in full, without exactness, simple
connectivity, or a growth condition. Theorem~\ref{survey:main-kahler} below
is therefore a special case of that claim. What \cite{ChangHanQiuTieYau2026}
provides for this case is a separate written proof, by an adaptation of the
method of \cite{OpenAI2026}, in which the required steps are proved in the
present setting and no uniformization or basin theorem of \cite{OpenAI2026}
is used as a premise. If \cite{OpenAI2026} is accepted, Theorem~\ref%
{survey:main-graph} also follows from Theorem~\ref{survey:main-development}, 
\cite[Theorem~1.1]{OpenAI2026}, and Proposition~\ref{survey:reconstruction},
without Sections~\ref{coord:construction} and~\ref%
{coord:surjectivity-section}.

Theorem~\ref{survey:main-development}, by contrast, has no counterpart in 
\cite{OpenAI2026} and is the principal new result. Its proof does not use
the K\"{a}hler uniformization theorem of \cite{OpenAI2026} as a premise,
although its analytic foundation adapts a substantial part of the method of
that preprint. The contributions specific to the Sasakian problem are the
construction of the analysis before a quotient is available, the treatment
of closed orbits and of the cone apex through closed transverse area, the
finite-period argument, and the strict reconstruction of the contact form. 

\emph{What is proved here.} This survey is an exposition of the results of 
\cite{ChangHanQiuTieYau2026} and of the architecture of their proofs; the
complete technical arguments are those of \cite{ChangHanQiuTieYau2026}.
Theorem statements taken from that paper are attributed explicitly. We give
full proofs of the short geometric and algebraic reductions, and describe
the long analytic steps by their precise inputs, outputs, and principal
mechanisms.

\section{Sasakian geometry and main statements}

\label{survey:statements}

\subsection{Contact geometry and Reeb direction}

All manifolds are assumed to be connected. A contact form on a $(2n+1)$%
-manifold, with $n\ge1$, is a one-form $\eta$ for which $\eta\wedge(d\eta)^n$
is nowhere zero. Its Reeb field is the uniquely determined vector field $\xi$
satisfying 
\begin{equation*}
\eta(\xi)=1,\qquad \iota_\xi d\eta=0.
\end{equation*}
The horizontal distribution is $D=\ker\eta$. A strictly pseudoconvex CR
structure consists of a complex structure $J$ on $D$, with an integrability
condition and a positive Levi form. Throughout this survey the normalization
is 
\begin{equation}  \label{survey:normalization}
g=g^T+\eta^2,\qquad d\eta(X,Y)=2g(JX,Y),\qquad \nabla^g_X\xi=JX,\qquad
\omega^T=\tfrac12d\eta.
\end{equation}
We extend $J$ by $J\xi=0$. The Sasakian condition may be written 
\begin{equation}  \label{survey:sasakian}
(\nabla^g_VJ)W=\eta(W)V-g(V,W)\xi.
\end{equation}
This fixes a sign convention that differs from some presentations. In
particular, all graph formulas below are derived using %
\eqref{survey:normalization}.

The field $\xi$ is a unit Killing field. On a complete manifold its flow
exists for every real time and acts by isometries. Locally, a flow box
separates the Reeb direction from a transverse slice. The Sasakian
identities make these slices K\"ahler, with holomorphic isometric changes of
transverse coordinates. The resulting connection and curvature are called
transverse. Positive transverse holomorphic bisectional curvature means
positivity of the K\"ahler bisectional curvature in each such chart. It is a
pointwise condition, without an assumed uniform positive lower bound.

\begin{definition}
A function is basic if $\xi f=0$. A differential form $\alpha $ is basic if $%
\iota _{\xi }\alpha =0$ and $\mathcal{L}_{\xi }\alpha =0$. Transverse
operators act on these objects in local Reeb charts and agree on overlaps.
We write $d_{\mathrm{bas}}^{c}$ and $\bar{\partial}_{\mathrm{bas}}$ for the
corresponding operators.
\end{definition}

Basicness is a condition on $M$ itself, namely invariance and horizontality.
This is what permits analysis before development.

\subsection{Global Reeb development}

Let 
\begin{equation*}
H=\overline{\{\varphi_t:t\in\mathbb{R}\}}\subset\func{Isom}(M,g)
\end{equation*}
be the closure of the Reeb flow. A closed orbit or a dense orbit in a torus
is compatible with local transverse K\"ahler geometry. A periodic action can
produce a manifold quotient or an orbifold, while an irrational flow can
produce a poorly separated leaf space. No K\"ahler uniformization theorem
resolves this issue simply by being applied to local flow boxes.

The first result of \cite{ChangHanQiuTieYau2026} removes this obstruction
under its curvature and topological hypotheses.

\begin{theorem}
\label{survey:main-development} Let $(M^{2n+1},\eta ,\xi ,J,g)$ be a
complete, simply connected, noncompact Sasakian manifold with strictly
positive transverse holomorphic bisectional curvature. Then the original
Reeb flow defines a free proper $\mathbb{R}$-action. Its quotient $%
(B,J_{B},h)$ is complete, simply connected, and noncompact, with strictly
positive holomorphic bisectional curvature and exact K\"{a}hler form. There
is a global trivialization 
\begin{equation}
M\cong B\times \mathbb{R}_{v},\qquad \eta =dv+\beta ,\qquad d\beta =2\omega
_{h},\qquad g=h+(dv+\beta )^{2}  \label{survey:developed}
\end{equation}%
preserving the original transverse complex structure.
\end{theorem}

This is Theorem 1.1 of \cite{ChangHanQiuTieYau2026}. The identification of $%
B $ with $\mathbb{C}^n$ is Theorem~\ref{coord:theorem} below. The word
development refers to the production of the global complete base.

\begin{remark}
\label{survey:sharpness} Neither simple connectivity nor strict positivity
can be dropped; compare \cite[Remark~8.4]{ChangHanQiuTieYau2026}.

\begin{enumerate}
\item \emph{Simple connectivity.} Divide the graph of Example~\ref%
{intro:cigar} by the translation $t\mapsto t+1$, which preserves all the
structure tensors. The quotient $\mathbb{C}\times (\mathbb{R}/\mathbb{Z})$
is complete and noncompact and has strictly positive transverse curvature,
but every Reeb orbit is closed. The same happens for the periodic
contactization used in Section~\ref{coord:periodic}. The orbit circle
generates the fundamental group and cannot be filled.

\item \emph{Strict positivity.} The regular Sasakian manifold $\mathbb{S}%
^{3}\times \mathbb{C}$ over $\mathbb{CP}^{1}\times \mathbb{C}$, obtained by
pulling back the Hopf circle bundle, is complete, simply connected, and
noncompact. Its transverse holomorphic bisectional curvature is nonnegative
but not strictly positive, and its Reeb flow is periodic.
\end{enumerate}
\end{remark}

\subsection{Strict Sasaki graph uniformization}

Our complex differential convention is 
\begin{equation}
d^{c}=\frac{i}{2}(\bar{\partial}-\partial ),\qquad dd^{c}f=i\partial \bar{%
\partial}f,\qquad d^{c}f=-\frac{1}{2}df\circ J  \label{survey:dc}
\end{equation}%
on real functions. For a smooth strictly plurisubharmonic function $\Phi :%
\mathbb{C}^{n}\rightarrow \mathbb{R}$, set 
\begin{equation*}
\omega _{h_{\Phi }}=dd^{c}\Phi ,\qquad \eta _{\Phi }=dt+2d^{c}\Phi ,\qquad
g_{\Phi }=h_{\Phi }+\eta _{\Phi }^{2}.
\end{equation*}%
The CR structure $J_{\Phi }$ is the horizontal lift of the standard complex
structure on $\mathbb{C}^{n}$. These tensors can be transported to the
hypersurface 
\begin{equation*}
\Sigma _{\Phi }=\{(z,w)\in \mathbb{C}^{n+1}:\func{Im}w=\Phi (z)\}.
\end{equation*}%
The metric assigned to this hypersurface is $g_{\Phi }$; it is not defined
by restricting the Euclidean metric of the ambient space. We call $(\mathbb{C%
}^{n}\times \mathbb{R},\eta _{\Phi },J_{\Phi },g_{\Phi })$, or equivalently $%
\Sigma _{\Phi }$ with the transported tensors, a \emph{strict Sasaki graph}.
The same object is called a strict Sasaki graph in \cite%
{ChangHanQiuTieYau2026}.

\begin{theorem}
\label{survey:main-graph} Under the assumptions of Theorem~\ref%
{survey:main-development}, there are a smooth strictly plurisubharmonic $%
\Phi :\mathbb{C}^{n}\rightarrow \mathbb{R}$ and a strict pseudohermitian
identification 
\begin{equation}
(M,\eta ,J,g)\cong \bigl(\mathbb{C}^{n}\times \mathbb{R},\ dt+2d^{c}\Phi ,\
J_{\Phi },\ h_{\Phi }+(dt+2d^{c}\Phi )^{2}\bigr).
\label{survey:graph-statement}
\end{equation}%
The base metric $h_{\Phi }$ is complete. The result holds for every CR
dimension $n\geq 1$.
\end{theorem}

This is Theorem 1.2 of \cite{ChangHanQiuTieYau2026}. A strict
pseudohermitian map preserves the contact form as well as the CR structure.
With the normalization fixed, it also preserves the associated Sasakian
metric.

\begin{corollary}[Universal covers]
\label{survey:cover} Let $M$ be a complete Sasakian manifold with strictly
positive transverse holomorphic bisectional curvature whose universal cover
is noncompact. Then the universal cover, with the lifted structure, is a
strict Sasaki graph with complete base metric as in Theorem~\ref%
{survey:main-graph}. In particular it is diffeomorphic to $\mathbb{R}^{2n+1}$%
.
\end{corollary}

\begin{proof}
The Sasakian identities and the curvature condition are local and lift to
the universal cover, and the lifted metric is complete because geodesics
lift. Theorem~\ref{survey:main-graph} applies to the simply connected,
noncompact cover.
\end{proof}

This is Corollary 10.7 of \cite{ChangHanQiuTieYau2026}.

\subsection{The exact K\"{a}hler case}

\begin{theorem}
\label{survey:main-kahler} Let $(B^{n},J_{B},h)$ be a complete, simply
connected, noncompact K\"{a}hler manifold with strictly positive holomorphic
bisectional curvature and exact K\"{a}hler form. Then $B$ is biholomorphic
to $\mathbb{C}^{n}$.
\end{theorem}

This is Corollary 1.3 of \cite{ChangHanQiuTieYau2026}. It is a special case
of the statement of \cite[Theorem~1.1]{OpenAI2026}, which assumes neither
exactness nor simple connectivity; see Section~\ref{survey:attribution}.

The proof of Theorem~\ref{survey:main-kahler} uses the same quotient-flow
and coordinate construction as the graph theorem. An exact K\"{a}hler
manifold can be contactized as $B\times \mathbb{R}$; for this product the
Reeb quotient is already known. The uniformization argument is therefore the
substantive step in Theorem~\ref{survey:main-kahler}. We return to this
relation in Section~\ref{survey:contact}.

The assumption of simple connectivity can be removed here, in contrast with
the Sasakian theorem.

\begin{corollary}
\label{survey:finite-pi1} Let $(X,J,h)$ be a complete noncompact K\"{a}hler
manifold of complex dimension $n$ with strictly positive holomorphic
bisectional curvature and exact K\"{a}hler form. Then $X$ is biholomorphic
to $\mathbb{C}^{n}$.
\end{corollary}

\begin{proof}
Datar, Pingali, and Seshadri \cite[Theorem~1.2]{DatarPingaliSeshadriPi1}
have shown that the fundamental group of a complete noncompact K\"{a}hler
manifold with positive holomorphic bisectional curvature is finite. The
universal cover $\widetilde{X}$ is therefore a finite cover. With the lifted
structure it is complete, noncompact, and simply connected, its bisectional
curvature is strictly positive, and its K\"{a}hler form is exact. Theorem~%
\ref{survey:main-kahler} gives $\widetilde{X}\cong \mathbb{C}^{n}$. The
finite deck group acts freely on $\mathbb{C}^{n}$. If it were nontrivial, it
would contain a cyclic subgroup of prime order $p$. By Smith theory \cite[%
Chapter~III]{BredonTransformationGroups}, a smooth action of such a group on
a finite-dimensional mod-$p$ acyclic manifold has a fixed point. Since $%
\mathbb{C}^{n}$ is contractible, this contradicts freeness. Hence the deck
group is trivial and $X\cong \mathbb{C}^{n}$.
\end{proof}

This is Remark 1.4 of \cite{ChangHanQiuTieYau2026}. Exactness of the K\"{a}%
hler form remains a hypothesis of the argument. By a different route, \cite[%
Proposition~7.5]{OpenAI2026} derives simple connectivity directly from the
curvature hypothesis, by contracting loops.

\section{Geometric core of Reeb development}

Development is proved by contradiction: a compact Reeb closure would carry
an all-time intrinsic transverse K\"{a}hler--Ricci flow with one global
basic potential, and its contraction on fixed compact sets contradicts an
affine identity for finitely many filled orbit periods.

\label{survey:development}

\subsection{Compact-closure analytic aspect}

The geometric argument uses the following analytic input from \cite%
{ChangHanQiuTieYau2026}; its construction is described in Section~\ref%
{ana:engine}.

\begin{theorem}
\label{survey:analytic-input} Let $M$ be a complete noncompact Sasakian
manifold with strictly positive transverse holomorphic bisectional
curvature, and suppose its Reeb closure $H$ is compact. Then the
constructions of \cite[Corollary 4.7, Theorem 7.5, and Lemma 7.6]%
{ChangHanQiuTieYau2026} give an all-time locally smooth transverse K\"{a}%
hler--Ricci flow $h_{t}$, smooth at $t=0$, with $h_{0}=g^{T}$ and fixed
transverse complex structure. There is a global smooth basic function $%
U(\cdot ,t)$, with $U(\cdot ,0)=0$, such that 
\begin{equation}
\omega _{t}=\tfrac{1}{2}d\eta -t\varrho _{0}+dd_{\mathrm{bas}}^{c}U(\cdot
,t),  \label{survey:flow-potential}
\end{equation}%
where $\varrho _{0}$ is the initial transverse Ricci form. Writing 
\begin{equation*}
A_{t}=\func{Ric}^{T}(h_{t}),
\end{equation*}%
the flow satisfies the following Hamilton--Cao matrix Harnack inequality 
\begin{equation}
\partial _{t}h_{t}=-A_{t},\qquad \partial
_{t}A_{t}+A_{t}h_{t}^{-1}A_{t}+t^{-1}A_{t}\geq 0\quad (t>0).
\label{survey:matrix-harnack}
\end{equation}%
Completeness of $h_{t}$ for $t>0$ is not part of the input required here.
\end{theorem}

For fixed $t$, we abbreviate $U_t=U(\cdot,t)$; a time derivative will always
be written $\partial_tU$. The global nature of $U$ in %
\eqref{survey:flow-potential} is essential. Locally chosen potentials would
not automatically give a single boundary identity on filling chains that
pass through several flow boxes.

The matrix inequality \eqref{survey:matrix-harnack} is extracted from joint
cotangent positivity \cite[Theorem~7.5]{ChangHanQiuTieYau2026} by the local
curvature calculation of \cite[Lemma~7.6]{ChangHanQiuTieYau2026}, and the
proof of joint positivity rests on closed-area compactness of holomorphic
discs on the smooth complex cone \cite[Theorem~6.6]{ChangHanQiuTieYau2026}.
These two results are stated as Theorems~\ref{ana:closed-area} and~\ref%
{ana:joint-positivity-thm} in Section~\ref{ana:engine}, where their proofs
are outlined. The geometric argument below uses joint positivity only
through its consequence \eqref{survey:matrix-harnack}.

\subsection{The circle calculation}

Suppose first that the hypothetical compact closure is a circle. Let $\gamma 
$ be a Reeb orbit of period $T>0$, and suppose it bounds a fixed compact
smooth singular two-chain $D$. Stokes' theorem and $\eta (\xi )=1$ give 
\begin{equation*}
\int_{D}\tfrac{1}{2}d\eta =\tfrac{1}{2}\int_{\gamma }\eta =\tfrac{T}{2}.
\end{equation*}%
Because $U_{t}$ is basic, $d_{\mathrm{bas}}^{c}U_{t}(\xi )=0$, hence 
\begin{equation*}
\int_{D}dd_{\mathrm{bas}}^{c}U_{t}=\int_{\gamma }d_{\mathrm{bas}}^{c}U_{t}=0.
\end{equation*}%
The evolving integral is therefore 
\begin{equation}
\int_{D}\omega _{t}=\tfrac{T}{2}-t\int_{D}\varrho _{0}.
\label{survey:circle-period}
\end{equation}%
No affine function of $t$ with the nonzero constant term $T/2$ can tend to
zero as $t\rightarrow \infty $. Thus compact-set decay of $\omega _{t}$,
once proved, rules out this situation.

Since $D$ has boundary $\gamma $, the exact form $\tfrac{1}{2}d\eta $ has
the nonzero integral $T/2$ over $D$.

\subsection{The torus period obstruction}

An irrational Reeb flow can be dense in a torus and have no closed Reeb
orbit. The replacement for \eqref{survey:circle-period} uses finitely many
closed loops generated by the torus lattice.

\begin{lemma}
\label{survey:period} Let a compact torus $H$ act smoothly on $M$. Let $\xi
\in \mathfrak{h}$ and let $\eta $ be an $H$-invariant one-form with $\eta
(\xi )=1$. At a fixed point $p$, choose period-one lattice generators $%
Y_{1},\ldots ,Y_{k}$, and assume each loop%
\begin{equation*}
\gamma _{i}(s)=\exp (sY_{i})p,
\end{equation*}%
$0\leq s\leq 1$, bounds a compact smooth singular two-chain $D_{i}$.

There cannot exist $t_j\to\infty$, a fixed smooth two-form $\varrho$, and $H$%
-invariant one-forms $\alpha_j$ with $\alpha_j(\xi)=0$, such that 
\begin{equation*}
\tfrac12d\eta-t_j\varrho+d\alpha_j\longrightarrow0
\end{equation*}
uniformly on the union of the chains $D_i$.
\end{lemma}

\begin{proof}
Write $\xi=\sum_i b_iY_i$, with fixed real coefficients, and set 
\begin{equation*}
\Per(\Omega)=\sum_i b_i\int_{D_i}\Omega.
\end{equation*}
For any invariant one-form $a$, the value $a_{\gamma_i(s)}(\dot\gamma_i(s))$
is constant along the orbit and equals $a_p(Y_i(p))$. Therefore 
\begin{equation}  \label{survey:stokes-functional}
\Per(da)=\sum_i b_i\int_{\gamma_i}a =\sum_i b_i a_p(Y_i(p))=a_p(\xi(p)).
\end{equation}
It follows that 
\begin{equation*}
\Per(\tfrac12d\eta)=\tfrac12,\qquad \Per(d\alpha_j)=0.
\end{equation*}
If $\Omega_j=\tfrac12d\eta-t_j\varrho+d\alpha_j$, then 
\begin{equation}  \label{survey:affine-period}
\Per(\Omega_j)=\tfrac12-t_j\Per(\varrho).
\end{equation}

Each of the finitely many smooth singular simplices has finite parametrized
area in any fixed auxiliary metric on a neighborhood of their compact union.
Consequently 
\begin{equation*}
|\Per(\Omega)|\le C_D\sup_{\cup_iD_i}|\Omega|
\end{equation*}
for a fixed constant $C_D$. The assumed convergence implies $\Per%
(\Omega_j)\to0$. Divide \eqref{survey:affine-period} by $t_j$ to obtain $\Per%
(\varrho)=0$. Equation \eqref{survey:affine-period} then gives $\Per%
(\Omega_j)=1/2$ for every $j$, a contradiction.
\end{proof}

This is the content of \cite[Lemma 8.1]{ChangHanQiuTieYau2026}. The
coefficients $b_i$ need not be positive. Neither positivity of the
functional nor embeddedness of the fillings is used. Simple connectivity
supplies continuous filling discs, and smooth approximation relative to the
boundary supplies the chains above. More generally, the argument needs only
that the single real class $\sum_i b_i[\gamma_i]$ vanish in $H_1(M;\mathbb{R}%
)$: one real singular chain with boundary $\sum_i b_i\gamma_i$ then replaces
the chains $D_i$, and $\Per$ becomes integration over it. That observation
weakens the topological requirement for the obstruction itself; simple
connectivity is still needed later, in the coordinate construction.

\subsection{Matrix Harnack inequality and contraction}

The next lemma is an ordinary differential inequality at each spatial point.
This is where curvature enters the period argument.

\begin{lemma}
\label{survey:contraction} Let $h_{t}$, $t\geq 0$, be a locally smooth
transverse K\"{a}hler--Ricci flow on a Sasakian manifold $M$, with fixed
transverse complex structure. Suppose that it satisfies %
\eqref{survey:matrix-harnack} and that $A_{0}>0$. For each compact $K\subset
M$, there are $a_{K},C_{K}>0$ such that 
\begin{equation}
h_{t}\leq C_{K}t^{-a_{K}}h_{0}\quad \text{on }K,\qquad t\geq 1.
\label{survey:compact-contraction}
\end{equation}%
The forms $\omega _{t}$, extended to vanish on the Reeb direction, tend to
zero as ordinary two-forms uniformly on $K$.
\end{lemma}

\begin{proof}
Fix a point and represent the Hermitian tensors by Gram matrices, so $%
h_t(v,v)=v^*h_tv$. For $t_0>0$, choose a moving frame by solving 
\begin{equation*}
E^{\prime }=\tfrac12h_t^{-1}A_tE,\qquad E(t_0)^*h_{t_0}E(t_0)=I.
\end{equation*}
Since $h_t^{\prime }=-A_t$, 
\begin{equation*}
\frac{d}{dt}(E^*h_tE) =\tfrac12E^*A_tE-E^*A_tE+\tfrac12E^*A_tE=0.
\end{equation*}
Thus the frame stays $h_t$-unitary. If $\widetilde A_t=E^*A_tE$,
differentiating with both frame terms gives 
\begin{align*}
\widetilde A_t^{\prime }&=E^{\prime
*}A_tE+E^*(\partial_tA_t)E+E^*A_tE^{\prime } \\
&=E^*(\partial_tA_t+A_th_t^{-1}A_t)E.
\end{align*}
The matrix Harnack inequality becomes 
\begin{equation*}
\widetilde A_t^{\prime }+t^{-1}\widetilde A_t\ge0,\qquad (t\widetilde
A_t)^{\prime }\ge0.
\end{equation*}
This is a Loewner-order inequality in a fixed vector space; no choice of
differentiable eigenvectors is needed.

On a fixed compact set, positivity at $t=0$ and smoothness give a single $%
t_0\in(0,1]$ and a constant $a_K>0$ with 
\begin{equation*}
t_0A_{t_0}\ge a_Kh_{t_0}.
\end{equation*}
The preceding monotonicity implies 
\begin{equation*}
A_t\ge\frac{a_K}{t}h_t,\qquad t\ge t_0.
\end{equation*}
For a fixed nonzero vector $v$, 
\begin{equation*}
\frac{d}{dt}\log h_t(v,v) =-\frac{A_t(v,v)}{h_t(v,v)} \le-\frac{a_K}{t}.
\end{equation*}
Integration gives 
\begin{equation*}
h_t\le(t_0/t)^{a_K}h_{t_0}.
\end{equation*}
Comparison of $h_{t_0}$ with $h_0$ on $K$ proves %
\eqref{survey:compact-contraction}.

Finally, the splitting $TM=D\oplus\R\xi$ and $J$ are fixed. For arbitrary
real vectors $V,W$, 
\begin{equation*}
\omega_t(V,W)=h_t(JV_D,W_D).
\end{equation*}
Cauchy--Schwarz and \eqref{survey:compact-contraction} give 
\begin{equation*}
|\omega_t(V,W)| \le C_Kt^{-a_K}|V|_{g_0}|W|_{g_0}.
\end{equation*}
This is the asserted convergence of ordinary two-forms.
\end{proof}

This proof is the moving-frame argument of \cite[Lemma 8.3]%
{ChangHanQiuTieYau2026}; in the K\"{a}hler setting the same argument appears
in the proof of \cite[Proposition~7.1]{OpenAI2026}. Its final observation is
needed because the filling chains in Lemma~\ref{survey:period} need not be
horizontal or holomorphic.

\subsection{Excluding compact closure}

Assume now the hypotheses of Theorem~\ref{survey:main-development} and
suppose $H$ is compact. It is a connected compact abelian Lie group, hence a
torus. Apply Theorem~\ref{survey:analytic-input}. The global one-form 
\begin{equation*}
\alpha_t=d^c_{\mathrm{bas}}U_t=-\tfrac12dU_t\circ J
\end{equation*}
annihilates $\xi$. Basicness makes $U_t$ invariant under the Reeb flow, and
continuity makes it invariant under its closure $H$. The same is true of $%
\alpha_t$. Cartan's formula gives 
\begin{equation*}
\iota_\xi d\alpha_t =\mathcal{L}_\xi\alpha_t-d(\alpha_t(\xi))=0.
\end{equation*}
Its ordinary derivative is therefore the basic two-form $dd^c_{\mathrm{bas}}
U_t$ in \eqref{survey:flow-potential}.

Strictly positive transverse bisectional curvature implies $A_0>0$ by
tracing. Lemma~\ref{survey:contraction} yields $\omega_t\to0$ on every fixed
compact set. Simple connectivity fills the finitely many lattice orbit
loops. Equation \eqref{survey:flow-potential} is now exactly the family
forbidden by Lemma~\ref{survey:period}. Compact closure is excluded.

\subsection{From a noncompact closure to a complete exact quotient}

\label{survey:quotient}

We now give the geometric steps that complete the proof of Theorem~\ref%
{survey:main-development}. A closed subgroup of a finite-dimensional Lie
group is a Lie group. The closure of a one-parameter subgroup is connected
and abelian, so 
\begin{equation*}
H\cong\mathbb{R}^a\times\mathbb{T}^b.
\end{equation*}
The Euclidean component of the Reeb subgroup has the form $t\mapsto tw$. If $%
w=0$, density forces $a=0$, so $H$ would be compact. Hence $w\ne0$. If a
sequence of Reeb isometries converges, its Euclidean components force the
corresponding times to converge. The limit is another Reeb isometry. The
Reeb subgroup is therefore closed and isomorphic to $\mathbb{R}$.

The isometry group of a complete Riemannian manifold acts properly. One way
to see the compactness involved is to control the image of a point and an
orthonormal frame: isometries with such data in a compact set admit a
subsequence converging locally, and the same argument for their inverses
identifies the limit as an isometry. A closed subgroup inherits properness.
Every stabilizer of a proper $\mathbb{R}$-action is compact, and $\mathbb{R}$
has no nontrivial compact subgroup. The Reeb action is thus free and proper.

The quotient map $\pi:M\to B$ is a smooth principal $\mathbb{R}$-bundle. Its
differential identifies $D$ with $TB$. The invariant transverse tensors
descend to $h$ and $J_B$. Transverse integrability gives an integrable $J_B$%
, and 
\begin{equation*}
\pi^*\omega_h=\tfrac12d\eta
\end{equation*}
gives $d\omega_h=0$. Thus $B$ is K\"ahler. For invariant horizontal lifts $%
\widehat X,\widehat Y$, 
\begin{equation*}
\widehat{\nabla^h_XY}=\nabla^T_{\widehat X}\widehat Y.
\end{equation*}
The Bott derivative in the Reeb direction kills the vertical component of
the bracket in the curvature calculation. Hence 
\begin{equation*}
\widehat{\func{Rm}^h(X,Y)Z} =\func{Rm}^T(\widehat X,\widehat Y)\widehat Z.
\end{equation*}
In particular, the quotient has the stipulated bisectional curvature.

To prove completeness, take a horizontal initial tangent vector and the
corresponding complete $g$-geodesic $\gamma$. Along it, 
\begin{equation*}
\frac{d}{ds}\eta(\dot\gamma) =g(\nabla^g_{\dot\gamma}\xi,\dot\gamma)
=g(J\dot\gamma,\dot\gamma)=0.
\end{equation*}
The geodesic stays horizontal and projects to a base geodesic defined for
all real time. Thus $h$ is geodesically complete.

Finally, a smooth principal $\mathbb{R}$-bundle is trivial. Its additive
transition functions form a cocycle of smooth real-valued functions, and a
partition of unity gives a global section $\sigma:B\to M$. Put $%
\beta=\sigma^*\eta$. The trivialization defined by the Reeb flow gives %
\eqref{survey:developed}, in particular $d\beta=2\omega_h$. The fiber is
contractible, so $B$ is homotopy equivalent to $M$, hence simply connected.
If $B$ were compact, Stokes' theorem would give 
\begin{equation*}
0<\int_B\omega_h^n =\frac12\int_Bd(\beta\wedge\omega_h^{n-1})=0.
\end{equation*}
This contradiction proves noncompactness and completes the geometric
argument. Theorem~\ref{survey:main-development} is thereby proved, granted
Theorem~\ref{survey:analytic-input}, whose construction is described in
Section~\ref{ana:engine}.

The hypotheses are used as follows. Simple connectivity fills orbit loops
and later passes to the base. Strict positivity supplies both the analytic
strict plurisubharmonic weights and the positive initial Ricci tensor needed
for contraction. Noncompactness enters the initial exhaustion and Busemann
analysis. Completeness of the original metric supports that analysis and the
proper isometric-action argument.

\section{Analytic construction before the quotient exists}

We state precisely, and outline the proofs of, the two technical results on
which the analysis rests: confinement of holomorphic cone discs by closed
transverse area, including near the cone apex; joint cotangent positivity of
the flow, which yields the Hamilton--Cao matrix Harnack inequality.

\label{ana:engine}

The analytic part of the argument begins under the temporary assumption that
the Reeb closure $H$ is compact. Its purpose is to construct a transverse K%
\"{a}hler--Ricci flow and a differential Harnack inequality without assuming
that the Reeb orbits already form a smooth complex manifold. This is the
analytic input isolated in Theorem~\ref{survey:analytic-input} and used in
the geometric argument above. The construction uses the original complete
Sasakian metric, local complex transversals, and the smooth complex cone.
The metric space 
\begin{equation*}
M/H
\end{equation*}%
is used only for distances and integration; it is not assumed to carry a K%
\"{a}hler structure.

We describe the construction in Sections~2--7 and Appendix~A of \cite%
{ChangHanQiuTieYau2026}, explaining the roles of its intermediate results
and their dependencies. The cotangent-disc strategy is adapted from \cite%
{OpenAI2026}. Its use here requires additional constructions because the
global K\"{a}hler base is precisely what the development theorem must
establish.

\subsection{Basic analysis and the distinction between scalar and form heat}

\label{ana:basic}

A function is \emph{basic} when it is constant along Reeb trajectories: $\xi
f=0$. A differential form is basic when it is horizontal and invariant under
the Reeb flow. Locally these objects descend to a complex transversal, so
operators such as $\bar\partial_{\mathrm{bas}}$ and $dd^c_{\mathrm{bas}}$
make sense before any global quotient exists. For compact Reeb closure,
continuity makes a basic function invariant under $H$ as well. We use the
normalization of \cite{ChangHanQiuTieYau2026} 
\begin{equation*}
d^c=\frac{i}{2}(\bar\partial-\partial),\qquad
dd^c=i\partial\bar\partial,\qquad \omega_0=\omega^T=\frac12d\eta.
\end{equation*}

The basic scalar Bochner identity is the first useful cancellation. For a
smooth real basic function $f$, we have 
\begin{equation*}
\frac{1}{2}\Delta _{g}|\nabla f|^{2}-\langle \nabla f,\nabla \Delta
_{g}f\rangle =|\func{Hess}^{T}f|^{2}+\func{Ric}^{T}(\nabla f,\nabla f).
\end{equation*}%
Although the ambient Ricci tensor differs from the transverse Ricci tensor,
the extra mixed Hessian terms cancel that difference. Consequently basic
scalar heat has the effective Bochner dimension $2n$. Ordinary scalar heat
preserves basicness because it commutes with the Reeb isometries. This gives
an intrinsic route to gradient bounds, orbital heat-kernel estimates, and
the basic Li--Yau inequality.

The corresponding statement for forms requires a different operator. In \cite%
{ChangHanQiuTieYau2026} one computes 
\begin{equation*}
\Delta_{H,g}\omega^T=4n\omega^T, \qquad \Delta_{\mathrm{bas},H}\omega^T=0,
\end{equation*}
where the first operator is the nonnegative ambient Hodge Laplacian and the
second is its transverse counterpart. Thus applying ambient Hodge heat would
destroy the stationary comparison form needed later. \cite[Theorem~2.5]%
{ChangHanQiuTieYau2026} constructs the appropriate basic form semigroup $%
\mathcal{H}_t$ using the transverse connection, including its Bott
derivative in the Reeb direction. In particular, 
\begin{equation*}
\mathcal{H}_t\omega^T=\omega^T,\qquad \Lambda\mathcal{H}_t A=P_t\Lambda
A,\qquad dd^c_{\mathrm{bas}} P_tf=\mathcal{H}_tdd^c_{\mathrm{bas}} f
\end{equation*}
for the stated classes of data; here $P_t=e^{t\Delta_g}$ and $\Lambda$ is
contraction with $\omega^T$. Positivity of forms is preserved. These are
operator statements on the complete total space, rather than consequences of
a quotient that has yet to be constructed.

The bounded-form theorem first establishes a controlled semigroup and
commutation for compactly supported functions, with specified current
extensions. A logarithmic canonical norm and its divisor current generally
fall outside that initial class. Their later treatment therefore requires
mass estimates, Gaussian tails, and a separate closed-current theorem.

\subsection{Two different functions: a controlled exhaustion and a strict
weight}

For a compact orbit $O=H\cdot o$, the orbital distance 
\begin{equation*}
r_{O}=d_{g}(\,\cdot \,,O)
\end{equation*}%
is proper and basic. The paired index-form argument in \cite[Lemma~2.1 and
Proposition~2.2]{ChangHanQiuTieYau2026} supplies transverse Levi comparison.
Its geometric point is that the endpoint may move in the Reeb direction;
choosing the vertical variation correctly cancels an otherwise unwanted
positive term in the second variation. Under strict transverse bisectional
positivity, an escaping ray in $M/H$ then yields a continuous basic Busemann
function $b$ satisfying 
\begin{equation*}
|b|\leq r_{O},\qquad dd_{\mathrm{bas}}^{c}b\geq \varepsilon _{K}\omega
^{T}\quad \hbox{on each compact set }K,\qquad \varepsilon _{K}>0.
\end{equation*}%
The Levi inequality is initially understood through supports or currents.

Two subsequent regularizations serve different purposes. \cite[Theorem~2.7]%
{ChangHanQiuTieYau2026} constructs a smooth proper basic function $u\geq 1$
with 
\begin{equation*}
u\asymp 1+r_{O},\qquad |du|\leq C,\qquad |dd_{\mathrm{bas}}^{c}u|\leq \frac{C%
}{u}.
\end{equation*}%
This is the controlled exhaustion used for cutoffs and completed domains.
The last estimate bounds only the transverse complex Hessian. \cite[%
Theorem~2.8]{ChangHanQiuTieYau2026} separately regularizes $b$ by heat. With 
$N=2n$, 
\begin{equation*}
\psi _{t}=P_{t}b,\qquad |\psi _{t}-b|\leq \sqrt{2Nt},\qquad |\nabla \psi
_{t}|\leq 1,\qquad dd_{\mathrm{bas}}^{c}\psi _{t}>0.
\end{equation*}%
The function $\psi _{t}$ supplies strict positivity for weighted $\bar{%
\partial}$ estimates. Its properness is not asserted.

Completeness and cutoff control come from $u$ and the initial metric; strict
complex convexity comes from $\psi _{t}$.

\subsection{Canonical sections turn curvature into scalar barriers}

\label{ana:canonical}

The next objective is a global scalar function whose transverse Levi form
dominates the initial Ricci form. Such a function controls the nonlinear
flow equation. The starting point is \cite[Theorem~3.1]%
{ChangHanQiuTieYau2026}, a complete-metric weighted basic $L^{2}$
solvability theorem for $\bar{\partial}_{\mathrm{bas}}$. Its curvature
positivity is measured by the usual weighted commutator on transverse $(n,1)$%
-forms. Haar averaging supplies basic cutoffs, so no compact quotient or
proper plurisubharmonic weight is required. The estimate corrects a globally
defined basic seed; prescribing an arbitrary point value still requires a
compatible seed construction.

When $H=S^{1}$, \cite[Proposition~3.2]{ChangHanQiuTieYau2026} constructs a
basic holomorphic section $S$ of the transverse canonical bundle, nonzero on
a chosen free orbit. Writing $w=\log |S|^{2}$, the CR Poincar\'{e}--Lelong
identity gives 
\begin{equation*}
dd_{\mathrm{bas}}^{c}w=\varrho _{0}+2\pi \lbrack \func{div}S],
\end{equation*}%
where $\varrho _{0}$ is the initial transverse Ricci form. The divisor
contribution is positive. Weighted estimates and mean-value arguments give
upper linear growth for $w$, and \cite[Proposition~3.4]%
{ChangHanQiuTieYau2026} controls its negative part in averaged $L^{1}$. This
is needed because logarithmic singularities cannot be discarded when heat is
applied.

\cite[Theorem~3.6]{ChangHanQiuTieYau2026} extends basic form heat to
positive closed basic currents with polynomial trace mass. For such a
current $T$, with $\mu =2\Lambda T$, 
\begin{equation*}
\mathcal{H}_{t}T=T+dd_{\mathrm{bas}}^{c}\int_{0}^{t}P_{s}\mu \,ds.
\end{equation*}%
The identity is distributional; the theorem includes the required closedness
and convergence assertions. With $R_{0}^{T}=2\Lambda \varrho _{0}$, \cite[%
Corollary~3.7]{ChangHanQiuTieYau2026} therefore obtains the smooth barrier 
\begin{equation*}
\Xi _{t}=P_{t}w-\int_{0}^{t}P_{s}R_{0}^{T}\,ds,\qquad dd_{\mathrm{bas}%
}^{c}\Xi _{t}=\varrho _{0}+\mathcal{H}_{t}\bigl(2\pi \lbrack \func{div}S]%
\bigr)\geq \varrho _{0}.
\end{equation*}%
The subtraction removes precisely the heat evolution of the Ricci form.

For a higher-dimensional compact torus closure, invariant canonical seeds
can be obstructed. Instead, \cite[Theorem~4.1]{ChangHanQiuTieYau2026}
constructs canonical sections transforming by characters of arbitrarily
small positive Reeb frequency $\lambda $. Their norms remain basic, although
the sections themselves need not be basic. The corresponding identity is 
\begin{equation*}
dd_{\mathrm{bas}}^{c}\log |S|^{2}=\varrho _{0}-2\lambda \omega
_{0}+D_{S},\qquad D_{S}\geq 0.
\end{equation*}%
The same regularization now gives, for every $\delta >0$, 
\begin{equation*}
dd_{\mathrm{bas}}^{c}\Xi _{\delta }\geq \varrho _{0}-\delta \omega
_{0},\qquad \Xi _{\delta }\leq C_{\delta }(1+r_{O})\quad \text{(\cite[%
Corollary~4.2]{ChangHanQiuTieYau2026}).}
\end{equation*}%
The constants may diverge as $\delta \downarrow 0$. The argument uses a
family of approximate barriers, not convergence to an exact barrier in the
irregular case.

\subsection{Constructing a flow without assuming its positive-time
completeness}

\label{ana:flow}

\cite[Theorem~4.6]{ChangHanQiuTieYau2026} uses the controlled exhaustion and
the Ricci barriers to construct a smooth basic transverse K\"{a}hler--Ricci
flow for every $t\geq 0$. Its scalar form is 
\begin{equation}
\omega _{t}=\omega _{0}-t\varrho _{0}+dd_{\mathrm{bas}}^{c}U(\,\cdot
\,,t),\qquad U(\,\cdot \,,0)=0,\qquad \partial _{t}U=\log \frac{\omega
_{t}^{n}}{\omega _{0}^{n}}.  \label{ana:localized-potential}
\end{equation}%
\cite[Corollary~4.7]{ChangHanQiuTieYau2026} verifies the theorem's
hypotheses from strict transverse bisectional positivity and compact Reeb
closure.

The proof first completes relatively compact exhaustion domains by auxiliary
metrics that become infinite at their boundaries. To solve the scalar
equation on the smooth total space, it extends the transverse Hessian to an
intrinsic horizontal operator on arbitrary functions and adds a Reeb second
derivative in the parabolic completion. The resulting principal symbol
controls every real direction. \cite[Lemma~4.5]{ChangHanQiuTieYau2026}
provides the local parabolic inverse. Uniqueness and symmetry then ensure
that the solutions are basic; on them the additional Reeb derivative
vanishes. Interior estimates permit exhaustion and continuation on each
finite time horizon.

With $V(R)=\func{Vol}_g\{r_O<R\}$, an essential quantitative input is the
averaged estimate, valid for $R\geq1$, 
\begin{equation*}
\frac{1}{V(R)}\int_{\{r_O<R\}}|\Xi_\delta|\,dV_g \leq A_\delta R+C\delta R^2,
\end{equation*}
with $C$ independent of $\delta$. The quadratic error is retained and
handled by choosing the parameters in the necessary order. It cannot be
absorbed into a linear bound with a fixed constant. The periodic branch has
the stronger estimate supplied by its exact barrier.

The output includes $0<\omega_t\leq\omega_0$ and finite-horizon bounds for $%
\rho=\log(\omega_0^n/\omega_t^n)$. Averaging the barrier estimate for $\rho$
over $\{r_O<R\}$ and then letting $\delta\downarrow0$ gives, for every
finite $T$, 
\begin{equation}
\sup_{0\leq t\leq T}\frac{1}{V(R)}\int_{\{r_O<R\}}\rho(x,t)\,dV_g=o(R^2)
\qquad (R\to\infty),  \label{ana:rho-average}
\end{equation}
and the bound $C_TR$ in the periodic branch. This is the information at
infinity on which the scalar comparison in Section~\ref{ana:envelopes}
rests. In the periodic branch one also has $\rho(x,t)\leq C_x(1+t)$ for all $%
t\geq0$. No global curvature bound at positive time is used. Even
monotonicity between arbitrary positive times is obtained later from Ricci
positivity. The expression ``localized flow'' refers to its construction and
estimates; the resulting potential $U$ is one globally defined basic
function. This global identity is used in the period argument of Section~\ref%
{survey:development}.

\subsection{The smooth complex cone}

Basic functions have restricted jets: their derivatives vanish along orbit
directions. A holomorphic-disc argument requiring arbitrary interpolation
cannot ignore this restriction. \cite[Section~5]{ChangHanQiuTieYau2026}
therefore works on the smooth complex cone 
\begin{equation*}
X=M\times \mathbb{R}_{\ell },\qquad Z=\frac{1}{2}(\partial _{\ell }-i\xi
),\qquad E=T^{1,0}X/\mathbb{C}Z,\qquad d^{c}\ell =\frac{1}{2}\eta ,\qquad
dd^{c}\ell =\omega ^{T}.
\end{equation*}%
The variable $\ell $ is logarithmic height; the missing cone apex
corresponds to $\ell \rightarrow -\infty $. Ordinary holomorphic functions
on $X$ retain the complex Reeb direction. \cite[Proposition~5.3]%
{ChangHanQiuTieYau2026} constructs finite-jet interpolation, an injective
holomorphic immersion, and spanning sections of $E$. A separate complete
auxiliary K\"{a}hler metric supports the weighted estimates. No
positive-curvature assertion about that auxiliary metric is needed.

The immersion is not asserted to be proper, so bounded coordinate functions
on a disc do not by themselves prevent the disc from escaping in $X$.
Interpolation provides functions and vector fields with which to measure and
deform discs; confinement of discs is the separate Theorem~\ref%
{ana:closed-area} below.

The difficult compactness statement is the following theorem. Throughout, $%
\Delta \subset \mathbb{C}$ denotes the unit disc, and $\omega
^{T}=dd^{c}\ell $ is regarded as a closed form on $X$.

\begin{theorem}
\label{ana:closed-area}Let $(M,\eta ,\xi ,J,g)$ be a connected complete
Sasakian manifold whose Reeb closure $H$ is compact. Assume that its
transverse holomorphic bisectional curvature is nonnegative and that $M$
carries a smooth basic strictly plurisubharmonic function $\psi $. Let $%
X=M\times \mathbb{R}_{\ell }$ be its smooth complex cone. Then for every
compact set $K\subset X$ and every $A_{\ast }<\infty $ there is a compact
set $K^{\prime }=K^{\prime }(K,A_{\ast })\subset X$ such that every
holomorphic disc $a:\overline{\Delta }\rightarrow X$, smooth up to the
boundary, with 
\begin{equation}
a(\partial \Delta )\subset K,\qquad \int_{\Delta }a^{\ast }\omega ^{T}\leq
A_{\ast },  \label{ana:disc-conditions}
\end{equation}%
satisfies $a(\overline{\Delta })\subset K^{\prime }$. Every sequence of such
discs has a subsequence converging holomorphically on compact subsets of $%
\Delta $. The same conclusions hold for holomorphic discs in $Y=T^{\ast
(1,0)}X$ whose boundaries lie in a fixed compact subset of $Y$ and whose
base projections satisfy \eqref{ana:disc-conditions}.
\end{theorem}

This is Theorem~6.6 of \cite{ChangHanQiuTieYau2026}. The area in %
\eqref{ana:disc-conditions} is measured by the \emph{closed transverse form}%
, which does not directly control the complex Reeb direction, so compactness
for complete targets does not apply directly. The theorem concerns the
original, possibly irregular, Reeb flow, and the weight $\psi $ need not be
proper \cite[Remark~6.7]{ChangHanQiuTieYau2026}. Under strict transverse
positivity such a weight is supplied by the smoothed Busemann function $\psi
_{t}$ of \cite[Theorem~2.8]{ChangHanQiuTieYau2026}, for any fixed $t>0$.

\begin{proof}[Outline of the proof]
We list the steps of \cite[Section~6]{ChangHanQiuTieYau2026} in the order in
which they are used.

\emph{Height normalization.} The complex Reeb action 
\begin{equation*}
\mathcal{A}_{\tau }(m,\ell )=(\varphi _{\func{Im}\tau }(m),\ell +\func{Re}%
\tau ),\qquad \tau \in \mathbb{C},
\end{equation*}%
is holomorphic and globally defined. Applying it with a variable holomorphic
parameter whose real part is minus the harmonic extension of the boundary
height produces discs with 
\begin{equation*}
\ell \circ a|_{\partial \Delta }=0,\qquad dd^{c}(\ell \circ a)=a^{\ast
}\omega ^{T}\geq 0,\qquad \ell \circ a\leq 0,
\end{equation*}%
the same transverse area, and boundary values in one compact set $%
K_{0}\subset M\times \{0\}$. Since $H$ is compact, compactness of the
normalized discs implies compactness of the original ones.

\emph{Anchored limits away from atoms.} The area bound, Markov's inequality,
and the Green representation of $-\ell \circ a$ give a set of uniformly
positive area on which the discs stay in a fixed compact set. Let $%
F_{X}:X\rightarrow \mathbb{C}^{N}$ be the injective holomorphic immersion of 
\cite[Proposition~5.3]{ChangHanQiuTieYau2026}. The bundle map 
\begin{equation*}
\mathsf{A}:E\longrightarrow \Lambda ^{2}\mathbb{C}^{N},\qquad \mathsf{A}%
([v])=dF_{X}(v)\wedge dF_{X}(Z),
\end{equation*}%
is well defined on the quotient $E=T^{1,0}X/\mathbb{C}Z$, holomorphic, and
injective. Griffiths semipositivity of $E$ makes $q=\log |\Lambda ^{n}%
\mathsf{A}|^{2}$ plurisubharmonic. The anchored Riesz estimate \cite[%
Lemma~5.10]{ChangHanQiuTieYau2026} then bounds $e^{-q\circ a}$ in $L_{%
\mathrm{loc}}^{3/2}$ off a locally finite set $\mathcal{Z}$ of possible
atoms, and hence bounds the transverse derivative in $L_{\mathrm{loc}}^{3}$.
Morrey's inequality in the proper metric space $M/H$ and interior Poisson
estimates for the height give a holomorphic limit $a:\Delta \setminus 
\mathcal{Z}\rightarrow X$.

\emph{Reduction of a puncture to a closed orbit.} Extra integrability \cite[%
Lemma~5.9]{ChangHanQiuTieYau2026} supplies a radial path of finite
transverse length. Positive-character functions $e^{\lambda \ell }f(m)$, $%
\lambda >0$, then reduce a nonremovable puncture to the alternative 
\begin{equation*}
\ell \circ a=c\log |z|+O(1),\qquad c>0,
\end{equation*}%
over a closed Reeb orbit through a point $p$ with $\varphi _{2\pi c}(p)=p$ 
\cite[Proposition~6.2]{ChangHanQiuTieYau2026}.

\emph{No concentration of strict-weight mass.} The functions $\psi \circ
a_{j}$ are subharmonic and bounded above, and their limit extends boundedly
across the puncture. A positive atom of the limiting Riesz measure would
contribute a positive multiple of $\log |z|$ to the Riesz decomposition of
the limit, contradicting its boundedness. Hence 
\begin{equation*}
\lim_{r\downarrow 0}\limsup_{j\rightarrow \infty
}\int_{\{|z|<r\}}dd^{c}(\psi \circ a_{j})=0.
\end{equation*}

\emph{Finite-pole confinement.} Near the closed orbit, homogeneous
transverse coordinates vanishing on the orbit \cite[Lemma~6.3]%
{ChangHanQiuTieYau2026} have Dirichlet energy controlled by this $\psi $%
-Levi mass, because $\psi $ is strictly plurisubharmonic. The finite-pole
confinement lemma \cite[Lemma~6.4]{ChangHanQiuTieYau2026} keeps the rescaled
discs in a compact tube on which a pilot character function does not vanish.
This contradicts the zero of positive order forced by the logarithmic
alternative, so every puncture is removable.

\emph{Apex exclusion and cotangent fibers.} Once all angular images lie in a
compact set $L\subset M$, choose $c_{L}>0$ with $dd_{\mathrm{bas}}^{c}\psi
\geq c_{L}\omega ^{T}$ on $L$. Then $\psi \circ a-c_{L}\,\ell \circ a$ is
subharmonic with boundary values at most $\sup_{K_{0}}\psi $, and the
maximum principle gives 
\begin{equation}
\frac{\inf_{L}\psi -\sup_{K_{0}}\psi }{c_{L}}\leq \ell \circ a\leq 0.
\label{ana:apex-bound}
\end{equation}%
This excludes approach to the apex $\ell \rightarrow -\infty $. Finally, a
fixed Griffiths-semipositive tangent metric on $X$ \cite[Lemma~5.7]%
{ChangHanQiuTieYau2026} has plurisubharmonic squared dual norm on $Y$.
Boundary maxima therefore bound the cotangent fibers once the bases are
confined, and Montel's theorem gives normal convergence.
\end{proof}

\subsection{Cotangent envelopes and the role of the ordered limits}

\label{ana:envelopes}

The goal of the next step is joint cotangent positivity of the flow %
\eqref{ana:localized-potential}. In a transverse holomorphic chart we write $%
z$ for the transverse coordinates, $\zeta $ for the fiber coordinates of the
transverse holomorphic cotangent bundle, and $w$ for complexified
logarithmic time, so that $t=e^{w+\bar{w}}$.

\begin{theorem}[Joint cotangent positivity]
\label{ana:joint-positivity-thm}Let $M$ be a complete, connected, noncompact
Sasakian manifold with strictly positive transverse holomorphic bisectional
curvature and compact Reeb closure $H$. Let $h_{t}$, $t\geq 0$, be the
all-time localized transverse K\"{a}hler--Ricci flow %
\eqref{ana:localized-potential} supplied by \cite[Theorem~4.6 and
Corollary~4.7]{ChangHanQiuTieYau2026}. Then in every transverse holomorphic
chart the function 
\begin{equation}
(z,\zeta ,w)\longmapsto |\zeta |_{h_{e^{w+\bar{w}}}^{-1}}^{2}
\label{ana:joint-positivity}
\end{equation}%
is plurisubharmonic.
\end{theorem}

This is Theorem~7.5 of \cite{ChangHanQiuTieYau2026}. Its inputs are the cone
analytic data of \cite[Section~5]{ChangHanQiuTieYau2026}, the basic scalar
comparison \cite[Proposition~7.1]{ChangHanQiuTieYau2026}, and the
closed-area compactness of Theorem~\ref{ana:closed-area}. The statement
concerns the \emph{squared dual norm}, jointly in space, cotangent fiber,
and complexified logarithmic time; as shown in the next subsection, it
yields both nonnegative transverse bisectional curvature and the matrix
Harnack inequality.

\begin{proof}[Outline of the proof]
The proof tests boundary averages of the evolving norm over holomorphic
cotangent discs equipped with a holomorphic clock $w$, normalized by $w(0)=0$%
; along such a disc the physical time is $te^{w+\bar{w}}$. The infimum of
these costs lies below the norm, since constant discs are admissible. The
task is to prove equality. Equality then gives the disc submean inequality
and hence \eqref{ana:joint-positivity}.

The transverse metric first receives a nondegenerate Hermitian extension to
the full cone tangent bundle, depending on $\epsilon >0$. If $\mu $ is the
covector's component on the complex Reeb generator, its dual norm has the
form 
\begin{equation*}
N_{\epsilon }=e^{2\epsilon \ell }\left( N_{h}+\frac{2}{\epsilon }|\mu
|^{2}\right) .
\end{equation*}%
Here a full covector is written $\pi +\mu \theta $, where $\theta =2\partial
\ell $, $\pi $ annihilates the holomorphic Reeb generator, and $N_{h}=|\pi
|_{h_{t}^{-1}}^{2}$. The fixed limiting variables are $r=\sqrt{\epsilon }%
\,\ell $ and $\nu =\mu /\sqrt{\epsilon }$, so the comparison norm tends to $%
|\pi |_{h_{t}^{-1}}^{2}+2|\nu |^{2}$. This extension is generally Hermitian
rather than K\"{a}hler. Its torsion contributions must therefore be included
in the cotangent cost identity. The cost identity of \cite[Proposition~5.11]%
{ChangHanQiuTieYau2026} gives a defect of order $\sqrt{\epsilon }N_{\epsilon
}$ on fixed compact space-time sets, improving to order $\epsilon
N_{\epsilon }$ when $\mu =0$. Radial rescaling in \cite[Lemma~7.3]%
{ChangHanQiuTieYau2026} places the local algebra in fixed center variables.
At $t=0$ the extension is Griffiths semipositive \cite[Lemma~7.2]%
{ChangHanQiuTieYau2026}, so $N_{\epsilon }(\cdot ,0)$ is plurisubharmonic on
the full cotangent bundle.

The envelope is localized and relaxed in two stages. For bounds $%
A_{j},R_{j},B_{j}\rightarrow \infty $ chosen from the flow data alone, let $%
v_{\epsilon ,j}^{\mathrm{raw}}(y,t)$ be the infimum of the boundary averages 
$\langle N_{\epsilon }(f,te^{w+\bar{w}})\rangle $ over holomorphic
full-cotangent discs $f$ with $f(0)=y$ and boundary in the region $%
\{u<A_{j},\ |r|<R_{j},\ N_{\epsilon }(\cdot ,0)<B_{j}^{2}\}$, and over
clocks keeping the physical time below a fixed horizon $T$; here $u$ is the
controlled exhaustion. Put 
\begin{equation*}
v_{j}=\liminf_{\substack{ \epsilon \downarrow 0  \\ (y^{\prime },t^{\prime
})\rightarrow (y,t)}}v_{\epsilon ,j}^{\mathrm{raw}}(y^{\prime },t^{\prime
}),\qquad v=\Bigl(\inf_{j}v_{j}\Bigr)_{\ast },
\end{equation*}%
where the star denotes lower-semicontinuous regularization. Constant discs,
initial semipositivity, and $h_{t}\leq h_{0}$ give 
\begin{equation}
|\pi |_{h_{0}^{-1}}^{2}+2|\nu |^{2}\leq v\leq |\pi |_{h_{t}^{-1}}^{2}+2|\nu
|^{2}.  \label{ana:envelope-bounds}
\end{equation}%
Scaling and height translation show that $v$ is complex homogeneous of
degree two in $(\pi ,\nu )$ and independent of $r$; Reeb invariance makes it
basic. Locally, $v$ may therefore be regarded as a function on the cotangent
bundle of a transverse chart times an inert complex line, with full fiber
dimension $n+1$.

To justify deformations of minimizing discs, the construction adds a
positive area penalty. For fixed localization and extension parameters,
bounded penalized energy allows Theorem~\ref{ana:closed-area} to confine
their images. Appendix~A of \cite{ChangHanQiuTieYau2026} supplies normalized
holomorphic frames and matrix boundary factorization. In its Gram convention
the factorization reads $L=H^{\ast }H$ on the circle. Its estimates use
boundary suprema and the half-derivative seminorm 
\begin{equation*}
D(a)^{2}=\sum_{k\in \mathbb{Z}}|k|\,\Vert a_{k}\Vert ^{2}.
\end{equation*}%
These controls make the variation estimates compatible with removal of the
area penalty. Since the area forms are closed, Stokes' theorem turns their
mixed variations into boundary expressions. The deformation radius may
depend on the interior compact set, whereas the final mixed-variation
constant depends on the controlled boundary data.

The limits are taken in the following order. At fixed localization $j$,
extension $\epsilon $, and matrix regularizer $\sigma $, one first takes the
minimizing-sequence and deformation-radius limits and removes the auxiliary
outer loss. The area coefficient is then sent to zero, followed by $\sigma $%
. A diagonal choice realizes these limits while $\epsilon \downarrow 0$.
Only afterward does one remove the localization by $j\rightarrow \infty $
and the final radial center penalty. In particular, no constant depending on
the interior confinement set is required to be uniform in $\epsilon $. The
time derivative is tested by a backward variation of the clock, which
decreases every physical time and therefore needs no margin below the
horizon $T$.

These limits give the envelope an infinitesimal supersolution property;
recall that $v$ is lower semicontinuous and is therefore tested from below.
For every smooth lower test $\varphi $ of $v$, independent of the inert
coordinate, whose Levi form has positive vertical block $C$, there is a
Hermitian form $K$ on the $(n+1)$-dimensional horizontal coordinate space,
which includes the inert line, such that 
\begin{equation}
K\geq 0,\qquad K\geq \func{Schur}(\partial \bar{\partial}\varphi ),\qquad
\partial _{t}\varphi \geq \func{tr}(C^{\mathsf{T}}K),
\label{ana:limiting-schur}
\end{equation}%
where $\func{Schur}$ is the Schur complement of the vertical block \cite[%
Lemma~A.5]{ChangHanQiuTieYau2026}.

The remaining comparison is finite-dimensional. In each full $(n+1)$%
-dimensional limiting cotangent fiber, one maximizes the determinant of a
positive quadratic form lying below the limiting envelope: 
\begin{equation*}
\det B=\max \bigl\{\det P:\ P>0,\ \zeta ^{\ast }P\zeta \leq v(x,\zeta ,t)%
\text{ for all }\zeta \bigr\}.
\end{equation*}%
Let $b_{t}$ be the matrix of the full limiting norm $|\pi
|_{h_{t}^{-1}}^{2}+2|\nu |^{2}$. By \eqref{ana:envelope-bounds}, $B\leq
b_{t} $, and the logarithmic determinant deficit $F=\log \det b_{t}-\log
\det B$ is upper semicontinuous and basic, with $0\leq F\leq \rho $.
Inequality \eqref{ana:limiting-schur}, combined with a contact-separation
argument for the maximizer, gives the scalar viscosity inequality 
\begin{equation*}
\partial _{t}F\leq e^{-F}\square _{h_{t}}F+(1-e^{-F})R_{h_{t}}.
\end{equation*}%
Here $\square _{h_{t}}=\Lambda _{h_{t}}dd_{\mathrm{bas}}^{c}$ and $R_{h_{t}}$
use the complex scalar normalization of the flow, rather than the real
scalar heat normalization $\Delta _{g}=2\Lambda dd_{\mathrm{bas}}^{c}$ used
earlier. The scalar comparison \cite[Proposition~7.1]{ChangHanQiuTieYau2026}
forces $F=0$, although the base is noncompact, no curvature bound is
available at positive time, and $h_{t}$ is not known to be complete. The
mechanism is as follows. On $[0,T)$ there is a basic function $\overline{F}$%
, smooth for $t>0$, with $F\leq \overline{F}\leq \rho $ and $\overline{F}%
(\cdot ,0)=0$, which solves the equality case of the inequality above.
Multiplying its equation by $e^{\overline{F}}$ and using $\partial
_{t}dV_{t}=-R_{h_{t}}dV_{t}$ for $dV_{t}=\eta \wedge \omega _{t}^{n}/n!$
cancels the curvature term: 
\begin{equation}
\partial _{t}\bigl[(e^{\overline{F}}-1)\,dV_{t}\bigr]=(\square _{h_{t}}%
\overline{F})\,dV_{t}.  \label{ana:volume-identity}
\end{equation}%
By \cite[Lemma~4.8]{ChangHanQiuTieYau2026} there is a positive basic weight $%
\chi $ on $M\times [0,T]$, comparable to $u^{-k}$ for a fixed large $k$,
with 
\begin{equation*}
dd_{\mathrm{bas}}^{c}\chi \leq C_{T}\,\chi \,\omega _{t},\qquad \partial
_{t}\chi \leq C_{T}(1+t^{\beta _{0}-1})\chi \quad \text{for some }\beta
_{0}>0.
\end{equation*}%
Its construction, and the vanishing of the cutoff errors at infinity, use
the averaged bound \eqref{ana:rho-average}. Integrating %
\eqref{ana:volume-identity} against $\chi $, moving $\square _{h_{t}}$ onto $%
\chi $, and using $\overline{F}\leq e^{\overline{F}}-1$, one obtains $%
\overline{F}=0$ from Gronwall's inequality, and hence $F=0$. Since $B\leq
b_{t}$ and the determinants agree, $B=b_{t}$; feasibility of $B$ and %
\eqref{ana:envelope-bounds} then give 
\begin{equation}
v=|\pi |_{h_{t}^{-1}}^{2}+2|\nu |^{2}.  \label{ana:envelope-equality}
\end{equation}%
This is equality of the envelope and the full limiting norm. Restricting to
genuine transverse discs with $\nu =0$ gives the required transverse
sub-mean inequality, hence \eqref{ana:joint-positivity}. The
Schur-complement estimates and the contact selection needed for this
reduction are given in \cite[Section~7 and Appendix~A]{ChangHanQiuTieYau2026}%
.
\end{proof}

\subsection{From joint positivity to the Harnack inequality}

After Theorem~\ref{ana:joint-positivity-thm}, extracting the needed
inequality is local. \cite[Lemma~7.6]{ChangHanQiuTieYau2026} regards $h_{t}$
as a Hermitian bundle metric over a transverse chart times the complex time
plane, with $t=e^{w+\bar{w}}$. Joint positivity of its squared dual norm is 
\emph{Griffiths nonnegativity} of this bundle metric. Write $A_{t}=\func{Ric}%
^{T}(h_{t})$ in its Hermitian tensor convention, so that%
\begin{equation*}
\partial _{t}h_{t}=-A_{t}.
\end{equation*}%
The time-time curvature block is 
\begin{equation*}
\Theta _{w\bar{w}}=tA_{t}+t^{2}\left( \partial
_{t}A_{t}+A_{t}h_{t}^{-1}A_{t}\right) .
\end{equation*}%
Its positivity gives 
\begin{equation}
\partial _{t}A_{t}+A_{t}h_{t}^{-1}A_{t}+t^{-1}A_{t}\geq 0.
\label{ana:matrix-harnack}
\end{equation}%
The spatial block gives nonnegative transverse bisectional curvature.
Tracing the full curvature block matrix in its fiber indices and evaluating
on $(X,t^{-1}\partial _{w})$ gives the scalar differential Harnack
inequality. The time-block trace uses the cancellation 
\begin{equation*}
\func{tr}_{h_{t}}(\partial _{t}A_{t})=\partial
_{t}R-|A_{t}|_{h_{t}}^{2},\qquad \func{tr}%
_{h_{t}}(A_{t}h_{t}^{-1}A_{t})=|A_{t}|_{h_{t}}^{2}.
\end{equation*}%
These conclusions follow from a tensor calculation in local charts.

The logarithmic time parametrization enters as follows. Since $\partial_w
t=t $ and $\partial_w\partial_{\bar w}t=t$, differentiating the bundle
metric produces both the $t^2\partial_tA_t$ term and the extra $tA_t$ term.
The connection product produces $t^2A_th_t^{-1}A_t $. Dividing by $t^2$
therefore gives the exact $t^{-1}A_t$ correction in %
\eqref{ana:matrix-harnack}. This correction gives the moving-frame
monotonicity used in the proof of Lemma~\ref{survey:contraction}.

\subsection{Conclusion of the development argument}

The preceding subsections supply everything asserted in Theorem~\ref%
{survey:analytic-input}: the all-time flow with one global basic potential
is \eqref{ana:localized-potential}, and the matrix Harnack inequality is %
\eqref{ana:matrix-harnack}. The proof of Theorem~\ref%
{survey:main-development} is therefore the one given in Section~\ref%
{survey:development}: the period obstruction of Lemma~\ref{survey:period}
and the contraction of Lemma~\ref{survey:contraction} exclude a compact Reeb
closure, and Section~\ref{survey:quotient} treats the noncompact closure.

\section{From the developed base to global holomorphic coordinates}

\label{coord:construction}

This section constructs holomorphic coordinates on the developed base. The
steps are completeness of the quotient flow, shrinking holomorphic charts
with one contraction exponent, polynomial models with an accumulated degree
bound, and a global embedding into $\mathbb{C}^{n}$. Section~\ref%
{coord:surjectivity-section} proves that the image is all of $\mathbb{C}^{n}$%
, and Section~\ref{survey:contact} recovers the contact form.

Reeb development produces a complete, simply connected, noncompact K\"{a}%
hler manifold $(B,J,h_{0})$ with strictly positive holomorphic bisectional
curvature and exact K\"{a}hler form $\omega _{0}$. It remains to construct
global holomorphic coordinates whose image is all of $\mathbb{C}^{n}$; this
is the following theorem.

\begin{theorem}
\label{coord:theorem} The developed K\"{a}hler base $B$ is biholomorphic to $%
\mathbb{C}^{n}$.
\end{theorem}

This is Theorem~10.2 of \cite{ChangHanQiuTieYau2026}. Its proof uses the
flow, chart, and polynomial constructions in \cite[Sections~9--10]%
{ChangHanQiuTieYau2026}, adapted from the analytic and dynamical method of 
\cite[Sections~7--9]{OpenAI2026}. The same construction applies when a
complete, simply connected, noncompact K\"{a}hler manifold with positive
bisectional curvature and exact K\"{a}hler form is given initially.

\begin{remark}
When $n=1$ this step is classical. The developed surface is complete, simply
connected, and noncompact, with Gaussian curvature $K\geq 0$, so its area
growth is at most $\pi R^{2}$ and logarithmic radial cutoffs have Dirichlet
energy tending to zero. That energy is conformally invariant, which excludes
the unit disc, and the uniformization theorem for simply connected surfaces 
\cite{Forster} gives $B\cong \mathbb{C}$. The details are in \cite[%
Section~10.5]{ChangHanQiuTieYau2026}.
\end{remark}

\begin{remark}
\label{coord:chau-tam}The construction is related to that of Chau and Tam 
\cite{ChauTam} as follows.

\begin{enumerate}
\item The coordinate construction follows a dynamical strategy also used by
Chau and Tam: holomorphic chart transitions are approximated by polynomial
models, and a normalized inverse iteration produces global coordinates. The
argument of \cite[Section~5]{ChauTam} uses uniform two-sided strict
contraction and an asymptotically orthogonal invariant splitting, obtained
in the preceding sections of that paper. These inputs yield uniformly
controlled lower triangular models whose forward compositions attract every
compact subset of $\mathbb{C}^{n}$. The estimates available here are
expressed in volume time and permit nonuniform contraction. Accordingly,
Proposition~\ref{coord:models} supplies the polynomial models and a
subsequential forward-degree bound, while \cite[Section~10]%
{ChangHanQiuTieYau2026} retains the inverse-domain estimates and uses Lemma~%
\ref{coord:surjectivity} to establish surjectivity. The uniform construction
of Chau and Tam motivates the method, but its hypotheses are not asserted
for the present sequence of transitions.

\item If $tR(o,t)$ is bounded, as follows from Shi's estimate under bounded
curvature and average quadratic decay of the scalar curvature, then the
Chau--Tam method applies. No such bound is available here.
\end{enumerate}
\end{remark}

\subsection{Free periodic contactization}

\label{coord:periodic}

Choose a smooth real one-form $\beta $ on $B$ with $d\beta =2\omega _{0}$
and set 
\begin{equation*}
P=B\times (\mathbb{R}/\mathbb{Z}),\qquad \eta _{P}=d\theta +\beta ,\qquad
g_{P}=h_{0}+\eta _{P}^{2}.
\end{equation*}%
This auxiliary Sasakian manifold has a free periodic Reeb action. Its metric
is complete: projection does not increase lengths, and the inverse image of
a compact base set is compact. It therefore falls within the intrinsic
analytic construction for compact Reeb closure. Basic objects on $P$ descend
to ordinary objects on $B$. In particular, the periodic construction
supplies an exact Ricci barrier and a descended K\"{a}hler--Ricci flow \cite[%
Proposition~9.1]{ChangHanQiuTieYau2026}.

The finite-period obstruction does not apply to $P$. The orbit circle in
this product does not bound a two-chain: the globally defined closed form $%
d\theta$ has integral one around it. When $B$ is simply connected, $\pi_1(P)=%
\mathbb{Z}$. Thus the filling hypothesis used in the finite-period
obstruction fails, and on $P$ the same analysis yields a flow rather than a
contradiction.

Writing $\varrho_0$ for the initial Ricci form, the resulting flow has the
global potential representation 
\begin{equation*}
\omega_t=\omega_0-t\varrho_0+dd^cU(\cdot,t),\qquad \partial_tU=\log\frac{%
\omega_t^n}{\omega_0^n}.
\end{equation*}
Joint cotangent positivity gives the matrix and scalar Harnack inequalities.
These imply positive Ricci curvature, decreasing metrics, and contraction on
each fixed compact set. Completeness of $h_t$ still needs proof; decreasing
a complete metric does not preserve completeness automatically.

\subsection{Completeness}

\label{coord:completeness}

In \cite{ChangHanQiuTieYau2026}, the scalar Harnack inequality is first
integrated along approximately minimizing paths. This requires only the
definition of distance as an infimum of lengths. It gives, for $%
0<t<t^{\prime }$, a comparison of the form 
\begin{equation*}
R(x,t)\leq \frac{t^{\prime }}{t}R(y,t^{\prime })\exp \!\left( \frac{%
C\,d_{h_{t}}(x,y)^{2}}{t^{\prime }-t}\right) ,
\end{equation*}%
where $R$ is the complex scalar curvature. The scalar curvature at a fixed
base point $o$ is bounded for all time. Indeed, the exact Ricci barrier on $%
P $ gives $\rho (o,t)\leq C(1+t)$ for $\rho =\log (\omega _{0}^{n}/\omega
_{t}^{n})$ \cite[Theorem~4.6]{ChangHanQiuTieYau2026}, one has $\partial
_{t}\rho =R$, and $tR(o,t)$ is nondecreasing by the matrix Harnack
inequality. Hence, for $t\geq 1$, 
\begin{equation*}
tR(o,t)\log 2\leq \int_{t}^{2t}R(o,t^{\prime })\,dt^{\prime }\leq \rho
(o,2t)\leq C(1+2t).
\end{equation*}%
Neither fact uses completeness of $h_{t}$, so the argument is not circular.
Taking $y=o$ and $t^{\prime }=t+1+d_{h_{t}}(x,o)^{2}$ in the comparison
yields 
\begin{equation*}
R(x,t)\leq \frac{C_{T}}{t}\bigl(1+d_{h_{t}}(x,o)^{2}\bigr),\qquad 0<t\leq T.
\end{equation*}%
To test completeness, use the compact initial balls $D_{L}=B_{h_{0}}(o,L)$
and let $\ell _{L}(t)$ be the least $h_{t}$ length needed to reach their
boundary from $o$. The real index form, applied to a minimizing exit segment
inside the compact set $\overline{D_{L}}$, gives 
\begin{equation*}
\ell _{L}^{\prime }(t)\geq -\frac{C_{T}}{\sqrt{t}}\bigl(1+\ell _{L}(t)\bigr)%
\quad \text{for almost every }t\in (0,T].
\end{equation*}%
Since $\ell _{L}(0)=L$, integration gives 
\begin{equation*}
1+\ell _{L}(t)\geq (1+L)e^{-2C_{T}\sqrt{t}}.
\end{equation*}%
For fixed $t$, this tends to infinity with $L$. A bounded $h_{t}$ ball
therefore cannot reach infinity in the initial geometry. This proves
completeness before the proof uses relatively compact evolving balls or
uniform local parametrizations \cite[Proposition~9.1]{ChangHanQiuTieYau2026}.

Unlike the exclusion of compact Reeb closure, which used contraction only on
finitely many fixed compact filling chains, the coordinate construction
continues inverse charts over an exhaustion and therefore needs this
completeness.

\subsection{Distortion and directional contraction}

\label{coord:distortion}

Once completeness and local curvature estimates are available, \cite%
{ChangHanQiuTieYau2026} constructs holomorphic local biholomorphisms 
\begin{equation*}
\phi :\mathbb{B}(r)\rightarrow B,
\end{equation*}%
centered in a fixed compact set, with $\phi ^{\ast }h_{t}$ uniformly
comparable to the Euclidean metric. Here $\mathbb{B}(r)\subset \mathbb{C}%
^{n} $ denotes a Euclidean ball. These maps need not initially be globally
injective on their domains. Pulling back by an exponential parametrization
and using controlled holomorphic coordinates avoids assuming a uniform
injectivity radius \cite[Lemma~9.2]{ChangHanQiuTieYau2026}.

The static distortion estimate compares the least and greatest singular
lengths $a,b$ of the center differential measured in the initial metric: 
\begin{equation*}
b\leq C(1+a)^{C}.
\end{equation*}%
Here the domain radius is fixed and the pullback initial metric satisfies 
\begin{equation*}
\phi ^{\ast }h_{0}\geq c\,g_{\mathrm{eucl}}
\end{equation*}%
for a fixed $c>0$; this holds for the charts above because%
\begin{equation*}
\phi ^{\ast }h_{0}\geq \phi ^{\ast }h_{t}\geq c\,g_{\mathrm{eucl}}.
\end{equation*}%
The constants depend on this radius, $c$, the compact set of centers, and
fixed local initial geometry, rather than on the total distortion. The proof
uses positive bisectional curvature to construct strictly plurisubharmonic
logarithmic dual-norm weights, followed by a weighted $\bar{\partial}$
estimate \cite[Lemma~9.3]{ChangHanQiuTieYau2026}. Its geometric consequence
is that volume contraction cannot be concentrated arbitrarily strongly in
only some directions.

The proof distinguishes three clocks: 
\begin{equation*}
t,\qquad \tau =\log t,\qquad s=\rho (o,t),\qquad \rho (x,t)=\log \frac{%
\omega _{0}^{n}}{\omega _{t}^{n}}(x).
\end{equation*}%
Physical time $t$ governs the flow; logarithmic time $\tau $ enters joint
positivity; the volume clock $s$ measures accumulated contraction. Since $%
\partial _{t}\rho =R$, 
\begin{equation*}
q(s):=\frac{ds}{d\tau }=tR(o,t).
\end{equation*}%
The Harnack inequality makes $q$ nondecreasing and eventually bounded below
by a positive constant. Moreover, 
\begin{equation}
s\longrightarrow \infty ,\qquad \liminf_{s\rightarrow \infty }\frac{q(s)}{s}%
\leq 2,\qquad \frac{\rho (x,t)}{s}\longrightarrow 1  \label{2026}
\end{equation}%
uniformly on fixed compact sets. The scalar bound rules out eventual growth $%
q(s)>2s$: it would force $s\gtrsim e^{2\tau }$, whereas $s\lesssim 1+e^{\tau
}$ \cite[Proposition~9.4]{ChangHanQiuTieYau2026}.

To see the role of distortion, let $a_{1}\leq \cdots \leq a_{n}$ be the
initial singular lengths of a currently unitary chart. Their product is $%
e^{\rho /2}$, while the distortion estimate bounds every $a_{i}$ by a fixed
power of $a_{1}$. Hence $a_{1}$ also grows exponentially in $s$.
Equivalently, every metric direction contracts. On each compact $K$ it
follows, as shown in \cite{ChangHanQiuTieYau2026}, that 
\begin{equation*}
e^{-2s}h_{0}\leq h_{t(s)}\leq e^{-c_{K}s}h_{0}
\end{equation*}%
eventually, for some $c_{K}>0$.

These bounds also control the Ricci tensor from below. For a fixed nonzero
covector at $o$, the logarithm of its squared $h_{t}$-dual norm is a convex
function of $\tau $ by joint positivity, and its derivative is a Rayleigh
quotient of $t\func{Ric}(h_{t})$. Comparing the derivative at clock $s$ with
the increment between the clocks $a_{0}s$ and $s$ gives constants $0<a_{0}<1$
and $b_{0}>0$ such that, for all large $s$, the least $h_{t}$-eigenvalue
satisfies 
\begin{equation}
\lambda _{\min }\bigl(t\func{Ric}(h_{t})\bigr)(o)\geq b_{0}\,q(a_{0}s)
\label{coord:ricci-lower}
\end{equation}%
\cite[Proposition~9.4]{ChangHanQiuTieYau2026}. This lower bound is what
makes the weights in Proposition~\ref{coord:models} positive.

\subsection{Inverse germs and one contraction exponent}

\label{coord:exponent}

At $o$, choose the uniformly controlled local parametrizations%
\begin{equation*}
\phi _{s}:\mathbb{B}(r_{0})\rightarrow B.
\end{equation*}%
Their inverse germs are continued over successively larger relatively
compact sets. The reason continuation becomes possible is contraction: fixed
paths and fixed filling homotopies eventually have sufficiently small
current length that their lifts stay inside the parametrizing ball. Simple
connectivity makes the resulting branches agree. This gives coherent
holomorphic maps $f_{s}$ on connected neighborhoods of an exhaustion, with 
\begin{equation*}
\phi _{s}\circ f_{s}=\mathrm{id}.
\end{equation*}%
Thus an established continued branch is an embedding on its domain. Neither
a global inverse $f_{s}:B\rightarrow \mathbb{B}(r_{0})$ for every fixed $s$
nor global injectivity of $\phi _{s}$ is assumed \cite[Proposition~9.6]%
{ChangHanQiuTieYau2026}.

Initially the estimates have compact-dependent rates, 
\begin{equation*}
\sup_{K}|f_{s}|\leq C_{K}e^{-a_{K}s}.
\end{equation*}%
The later argument requires one positive exponent that works for every fixed
compact set. Apply plurisubharmonic compactness to 
\begin{equation*}
v_{s}=s^{-1}\log |f_{s}|.
\end{equation*}%
Every noncollapsed subsequential limit is globally bounded above and
plurisubharmonic. The Liouville lemma makes it constant; the estimate near $%
o $ bounds that constant above by one fixed negative number. The alternative
is collapse to $-\infty $, which gives still faster decay. Consequently
there is $\sigma >0$, independent of $K$, such that 
\begin{equation*}
\sup_{K}|f_{s}|\leq e^{-\sigma s}\qquad (s\gg _{K}1).
\end{equation*}%
The starting time may depend on $K$; the exponent does not \cite[Lemma~9.5
and Proposition~9.6]{ChangHanQiuTieYau2026}.

This improvement concerns functions, rather than a uniform lower bound for
curvature throughout the manifold. As the compact set grows, its geometric
constants can deteriorate. The normalized logarithms remove multiplicative
constants, and the Liouville argument prevents a limiting decay rate from
varying spatially. It transfers the fixed negative rate detected near the
base point to every fixed compact set. The entire manifold is still handled
through an exhaustion, with later and later starting times.

The transition maps point from the earlier coordinates to the later ones: 
\begin{equation*}
F_{s,u}=\phi_u^{-1}\phi_s,\qquad \phi_uF_{s,u}=\phi_s,\qquad
f_u=F_{s,u}f_s\quad(u\geq s).
\end{equation*}
The inverse in the first expression denotes the continued local branch. At
their center, 
\begin{equation*}
\|DF_{s,u}(0)\|\leq1,\qquad |\det DF_{s,u}(0)|=e^{-(u-s)/2},\qquad
\|DF_{s,u}(0)^{-1}\|\leq e^{(u-s)/2}.
\end{equation*}
The determinant identity explains why volume time is natural for the
coordinate construction.

\subsection{Finite polynomial models}

Shrinking inverse coordinates themselves converge to zero. One must undo
their contraction coherently, while controlling nonlinear transition terms.
Write $J_{d}$ for truncation through total degree $d$ at zero, and for
polynomial automorphisms put 
\begin{equation*}
G_{k,l}=G_{l-1}\circ \cdots \circ G_{k}\quad (l>k),\qquad G_{k,k}=\mathrm{id}%
.
\end{equation*}%
An estimate $e^{o(s_{k})}$ means $e^{\epsilon _{k}s_{k}}$ with $\epsilon
_{k}\rightarrow 0$ after all fixed parameters have been chosen. The
finite-jet normalization is the following statement about the transition
maps $F_{s,u}$ of the preceding subsection.

\begin{proposition}[Polynomial models with a degree subsequence]
\label{coord:models}Fix an integer $d\geq 2$ and a macro width $0<\kappa <1$%
. After a sufficiently late start there is a grid $s_{k}\rightarrow \infty $%
, containing the macro endpoints $S_{j}=e^{\kappa j}$, such that 
\begin{equation}
c_{\kappa }\sqrt{s_{k}}\leq \Delta s_{k}:=s_{k+1}-s_{k}\leq (e^{\kappa
}-1)s_{k}.  \label{coord:grid}
\end{equation}%
With $F_{k}=F_{s_{k},s_{k+1}}$, there are polynomial local changes $H_{k}$
and polynomial automorphisms $G_{k}$ of $\mathbb{C}^{n}$, all fixing $0$,
such that 
\begin{equation}
J_{d}(H_{k+1}\circ F_{k})=J_{d}(G_{k}\circ H_{k}).
\label{coord:jet-identity}
\end{equation}%
The degrees of $H_{k}$, $G_{k}$, and $G_{k}^{-1}$ are bounded independently
of $k$. The coefficients of $H_{k}$ and of its inverse $d$-jet are $%
e^{o(s_{k})}$, and $H_{k}^{\prime }(0)$ and its inverse have polynomial
bounds in $s_{k}$. For a constant $C_{d}$ depending only on $d$ and $n$, 
\begin{equation}
\Vert G_{k}\Vert _{\mathrm{coeff}}+\Vert G_{k}^{-1}\Vert _{\mathrm{coeff}%
}\leq \exp \bigl(C_{d}\Delta s_{k}+o(s_{k})\bigr),\qquad \Vert G_{k}^{\prime
}(0)^{-1}\Vert \leq s_{k}^{C}e^{\Delta s_{k}/2};  \label{coord:model-bounds}
\end{equation}%
in particular, $C_{d}$ is independent of $\kappa $. Finally, for some finite 
$D$, 
\begin{equation}
\deg G_{0,k}\leq D\,s_{k}  \label{coord:degree}
\end{equation}%
on an unbounded subsequence of macro endpoints.
\end{proposition}

This is Proposition~9.7 of \cite{ChangHanQiuTieYau2026}, where the macro
width is denoted $h$; the method is the polynomial normalization of \cite[%
Section~8]{OpenAI2026}. The $G_{k}$ have global polynomial inverses, whereas
the $H_{k}$ are only local changes of coordinates. The individual degrees
are uniformly bounded, but the accumulated bound \eqref{coord:degree} does
not follow from this: degrees can multiply under composition. The
independence of $C_{d}$ from $\kappa $ allows the Taylor order to be chosen
before the grid is made sufficiently fine.

\begin{proof}[Outline of the proof]
The construction in \cite[Section~9.5]{ChangHanQiuTieYau2026} has seven
steps.

\emph{(1) Volume correction.} The normalized logarithmic Jacobians are
summed along later transitions: 
\begin{equation*}
p_{k}=\log \frac{\det F_{k}^{\prime }}{\det F_{k}^{\prime }(0)},\qquad \ell
_{k}=\sum_{l\geq k}J_{d-1}(p_{l}\circ F_{s_{k},s_{l}})=J_{d-1}(p_{k}+\ell
_{k+1}\circ F_{k}).
\end{equation*}%
The series converges coefficientwise, with polynomial bounds in $s_{k}$. A
triangular polynomial $V_{k}$ with $J_{d-1}\log \det V_{k}^{\prime }=\ell
_{k}$ makes the $d$-jet of $V_{k+1}F_{k}V_{k}^{-1}$ a \emph{constant-volume
jet}: its Jacobian determinant agrees with its center value through degree $%
d-1$.

\emph{(2) Realizing jets globally.} Every invertible constant-volume $d$-jet
fixing zero is realized by a linear map composed with finitely many
polynomial shears $z\mapsto z+c\,l(z)^{m}v$, $l(v)=0$, each of determinant
one. Degrees and inverse degrees are therefore bounded by a number $D_{d}$
depending only on $n$ and $d$.

\emph{(3) Ordering of rates.} If a step of logarithmic-time length $\Delta
\tau $ has center derivative $\func{diag}(e^{-\mu _{1}\Delta \tau /2},\ldots
,e^{-\mu _{n}\Delta \tau /2})$ in singular-vector coordinates, with $0\leq
\mu _{1}\leq \cdots \leq \mu _{n}$, joint cotangent positivity and the strip
maximum principle give, in the endpoint unitary frames, 
\begin{equation*}
(t\func{Ric})_{\mathrm{start}}\leq \func{diag}(\mu _{1},\ldots ,\mu
_{n})\leq (t\func{Ric})_{\mathrm{end}}.
\end{equation*}%
Hence each ordered rate is nondecreasing along successive steps, although
the singular frames change and no two curvature matrices need commute.

\emph{(4) Grid and allowed monomials.} Fix an integer $N$ with $e^{-\kappa
N}\leq a_{0}$, where $a_{0}$ is the constant in \eqref{coord:ricci-lower}. A
macro index $j$ is \emph{flagged} when 
\begin{equation}
\log q(S_{j+1})-\log q(S_{j-N})>M,  \label{coord:flag}
\end{equation}%
where the threshold $M$ is fixed after the degree bound $D_{d}$ of step (2).
The macro intervals with index in $[j-N,j+1+N)$, for some flagged $j$, are
declared bad and treated as single steps; the remaining, regular macro
intervals are divided into steps of length comparable to $\sqrt{S_{j}}$. On
regular intervals, \eqref{coord:ricci-lower} and step (3) make every rate $%
\mu _{i}$ comparable to $q(S_{j})$. With $\theta _{j}=q(S_{j})/j^{2}$ and
bounded positive multipliers $\lambda _{j}$, weights satisfying $\lambda
_{j}(\mu _{i}-\theta _{j})\leq w_{k,i}\leq \lambda _{j}(\mu _{i}-0.9\,\theta
_{j})$ are attached to the coordinates. Since $\theta
_{j}/q(S_{j})=j^{-2}\rightarrow 0$, the lower bounds are positive for large $%
j$, and the common scale of the $\lambda _{j}$ is chosen so that all weights
are at least one. A monomial $z^{\beta }$ in component $i$ is allowed if $%
\sum_{l}\beta _{l}w_{k,l}\leq w_{k,i}$. A forbidden monomial of degree $%
m\geq 2$ has the rate gap 
\begin{equation*}
\sum_{l}\beta _{l}\mu _{l}-\mu _{i}>0.8\,\theta _{j}.
\end{equation*}%
Allowed maps are triangular and preserve the componentwise degree bounds $%
\deg P_{i}\leq w_{k,i}$.

\emph{(5)--(6) Linear alignment and homological equations.} Unipotent
triangular changes align the jumps between singular frames with the weights.
Forbidden terms are then removed by a backward homological equation, which
the rate gap makes solvable with the stated estimates, while allowed terms
are kept in the triangular models $G_{k}$.

\emph{(7) Degree accounting.} In a bad component of $L$ macro steps the
degrees may be multiplied by $D_{d}^{L}$. Such a component contains at least 
$L/(3(2N+1))$ flagged indices whose growth intervals in \eqref{coord:flag}
do not overlap, and $\log q$ increases by more than $M$ over each. For $M$
large compared with $(2N+1)\log D_{d}$, the growth of $q$ therefore exceeds $%
D_{d}^{L}$, and the degree bounds are reset to the new weights at the next
regular step. On an initial part of a bad component at most one fixed factor
is lost, however long that part is. Since $\liminf_{s\rightarrow \infty
}q(s)/s\leq 2$ and $q$ is nondecreasing, there are macro endpoints $%
S_{j_{r}}\rightarrow \infty $ with $q(S_{j_{r}})\leq 3e^{\kappa }S_{j_{r}}$.
At these endpoints the degree bookkeeping gives $\deg G_{0,k}\leq
C\,q(S_{j_{r}})\leq D\,s_{k}$, which is \eqref{coord:degree}.
\end{proof}

We note two features of the normalization. First, an inverse Taylor jet is
only an algebraic inverse modulo terms of degree greater than $d$. Its
existence says nothing about the global invertibility of the corresponding
polynomial. For this reason the required jets are realized by polynomial
automorphisms, namely finite compositions of polynomial shears with
determinant one, while the contracting linear determinant is retained (steps
(1)--(2) above). This separates the local approximation task from the global
inversion required in backward iteration.

Second, the models need not reproduce every nonlinear term. After a point
has entered a sufficiently small coordinate ball, a remainder of order $d+1$
is exceptionally small. The proof chooses $d$ large enough that this
remainder remains summable even after the subsequent inverse maps amplify
it. Terms of lower order that cannot be removed with the needed estimates
are kept in the models. Their degree is then controlled using the ordered
contraction rates. Thus finite-order matching suffices, but a merely formal
conjugacy, without estimates on coefficients and domains, would not supply
the global map.

\subsection{Backward convergence and a global embedding}

\label{coord:backward}

The backward argument uses two families of compatible orbits: the points $%
z_{k}=f_{s_{k}}(x)$ for $x$ in a fixed compact exhaustion set, and the
orbits $z_{l}=F_{s_{k},s_{l}}(z)$ with $|z|\leq e^{-\gamma s_{k}}$ and $%
l\geq k$ for a suitable fixed $\gamma >0$. The first family is controlled by
the common exponent. For the second, there is a fixed $C_{0}>1$ such that $%
\phi _{s_{k}}$ maps the ball of radius $e^{-C_{0}s_{k}}$ into a fixed
compact set, so the common exponent gives $|F_{s_{k},s_{l}}|\leq e^{-\sigma
s_{l}}$ there, while the transitions are uniformly bounded on a fixed ball.
Three-circle interpolation between these two balls yields 
\begin{equation*}
\sup_{|z|\leq e^{-\gamma s_{k}}}|F_{s_{k},s_{l}}(z)|\leq e^{-c\gamma
s_{l}}\qquad (l\geq k),
\end{equation*}%
with $c>0$ independent of $k$ and $l$ \cite[Proposition~9.6]%
{ChangHanQiuTieYau2026}. The parameters are chosen in the following order 
\cite[Section~10.3]{ChangHanQiuTieYau2026}: the common exponent $\sigma $,
then $0<\gamma ^{\prime }<\sigma /2$, then a sufficiently small $0<\gamma
<\gamma ^{\prime }$, then the jet order $d$, then the macro width $\kappa $,
and last the starting index.

Set $\zeta _{k}=H_{k}(z_{k})$. Matching Taylor coefficients through order $d$
in \eqref{coord:jet-identity} then gives 
\begin{equation*}
|\zeta _{k+1}-G_{k}(\zeta _{k})|\leq e^{-10s_{k}}.
\end{equation*}%
On explicitly specified shrinking balls, the inverse maps satisfy $\func{Lip}%
(G_{k}^{-1})\leq e^{s_{k+1}-s_{k}}$. Backward iteration therefore
accumulates an error bounded by 
\begin{equation*}
\sum_{i=k}^{\infty }e^{-10s_{i}+s_{i+1}-s_{k}}\leq e^{-6s_{k}}
\end{equation*}%
after a late start. The induction proves simultaneously that the iterates
remain in the balls where the inverse estimate holds. This domain check is
part of the convergence proof \cite[Lemma~10.3]{ChangHanQiuTieYau2026}.

The corrected coordinates consequently converge on every fixed compact set: 
\begin{equation*}
\Psi =\lim_{l\rightarrow \infty }G_{0,l}^{-1}H_{l}f_{s_{l}}:B\longrightarrow 
\mathbb{C}^{n}.
\end{equation*}%
Coherence makes the limits agree on overlaps. On a fixed connected
relatively compact set containing $o$, the approximating maps are eventually
embeddings: $f_{s_{l}}$ is a continued inverse branch, $H_{l}$ is injective
on the small captured ball, and $G_{0,l}^{-1}$ is a global automorphism.
Their center differentials agree and are invertible. Hurwitz applied to
Jacobian determinants gives a nonsingular limit differential everywhere. Two
distinct points with the same limiting image would produce overlapping
images of disjoint local inverse neighborhoods for the approximants,
contradicting their eventual injectivity. Thus $\Psi $ is a biholomorphism
onto an open set $\Omega \subset \mathbb{C}^{n}$ \cite[Section~10.4]%
{ChangHanQiuTieYau2026}.

Local uniform convergence first produces a holomorphic map. The preserved
center differential rules out collapse, the Jacobian argument establishes
local invertibility, and the eventual embedding argument establishes global
injectivity. Only then may a compact subset of $\Omega$ be pulled back to a
compact subset of $B$ and the common capture estimate applied to that
preimage.

\section{Surjectivity}

\label{coord:surjectivity-section}

It remains to prove surjectivity. We use the following forward-degree
criterion, which is \cite[Lemma~10.1]{ChangHanQiuTieYau2026}; it isolates
the argument of \cite[Section~9.4]{OpenAI2026}.

\begin{lemma}[Forward-degree surjectivity criterion]
\label{coord:surjectivity} Let $\Omega \subset \mathbb{C}^{n}$ be open and
contain $0$. Suppose polynomial automorphisms $P_{j}$ and numbers $%
s_{j}\rightarrow \infty $ satisfy, for fixed $D>0$ and $0<b<a$:

\begin{enumerate}
\item 
\begin{equation*}
\deg P_{j}\leq Ds_{j}
\end{equation*}%
along an infinite subsequence;

\item for every compact $K\subset \Omega $,%
\begin{equation*}
\sup_{K}|P_{j}|\leq e^{-as_{j}}
\end{equation*}%
eventually;

\item 
\begin{equation*}
P_{j}^{-1}(\mathbb{B}(e^{-bs_{j}}))\subset \Omega
\end{equation*}%
eventually.
\end{enumerate}

Then%
\begin{equation*}
\Omega =\mathbb{C}^{n}.
\end{equation*}
\end{lemma}

\begin{proof}
A vector polynomial $P$ of degree $m$ satisfies 
\begin{equation*}
\sup_{\mathbb{B}(R_2)}|P| \leq (R_2/R_1)^m\sup_{\mathbb{B}(R_1)}|P|, \qquad
0<R_1<R_2.
\end{equation*}
Indeed, for unit vectors $v,\alpha$, apply the maximum principle on the
exterior disc, including infinity, to $\lambda^{-m}\langle P(\lambda
v),\alpha\rangle$. This bounds the scalar polynomial at $|\lambda|\geq R_1$
by its boundary maximum times $(|\lambda|/R_1)^m$. The ordinary disc maximum
principle handles smaller $|\lambda|$. Taking suprema over $\lambda,v,\alpha$
proves the estimate.

Suppose $R_*:=\sup\{R:\mathbb{B}(R)\subset\Omega\}<\infty$. Choose $%
R_1<R_*<R_2$ sufficiently close that $D\log(R_2/R_1)<a-b$. The closed ball
of radius $R_1$ is compactly contained in $\Omega$. Along the degree
subsequence, the polynomial estimate and assumption~(2) give 
\begin{equation*}
\sup_{\mathbb{B}(R_2)}|P_j| \leq \exp\bigl((-a+D\log(R_2/R_1))s_j\bigr) %
<e^{-bs_j}.
\end{equation*}
Assumption~(3) now implies $\mathbb{B}(R_2)\subset\Omega$, contradicting the
definition of $R_*$. Therefore $R_*=\infty$.
\end{proof}

For the coordinate construction take $P_k=G_{0,k}$, with $G_{0,k}$ from
Proposition~\ref{coord:models}. The common exponent gives, on every compact $%
K\subset\Omega$, 
\begin{equation*}
\sup_K|G_{0,k}|\leq e^{-(\sigma/2)s_k}.
\end{equation*}
With $0<\gamma^{\prime }<\sigma/2$ as chosen in Section~\ref{coord:backward}%
, \cite{ChangHanQiuTieYau2026} also proves 
\begin{equation*}
G_{0,k}^{-1}\bigl(\mathbb{B}(e^{-\gamma^{\prime }s_k})\bigr)\subset\Omega.
\end{equation*}
This is a full inverse-ball inclusion. It follows by comparing $%
G_{0,k}\Psi\phi_{s_k}$ with $H_k$ on a ball of radius $e^{-\gamma s_k}$,
where $\gamma<\gamma^{\prime }$, and solving the resulting small
perturbation of an invertible linear map by contraction. Global injectivity
of $\phi_{s_k}$ is unnecessary. The degree subsequence \eqref{coord:degree}
supplies the remaining hypothesis, so the lemma applies with $a=\sigma/2$
and $b=\gamma^{\prime }$.

The strict gap $a>b$ explains why the earlier common exponent was needed.
Exponential smallness on the known image can then absorb the polynomial
growth incurred by enlarging a ball slightly beyond that image. The
inverse-ball inclusion forces the enlarged ball back into the image. The two
inputs have different meanings: capture controls the forward models on
points already known to lie in $\Omega$, whereas inverse-ball containment
supplies a region known in advance to belong to that image. The polynomial
degree estimate connects these pieces of information across its possible
boundary.

\section{Recovering the contact form and the Sasaki graph}

\label{survey:contact}

The coordinate construction identifies the complex manifold underlying the
developed base. The original metric and contact form remain to be expressed
in those coordinates. This step is a global reconstruction based on
exactness and the solvability of a $\bar\partial$ equation on $\mathbb{C}^n$%
. We give it in detail, following Propositions~10.4--10.5 of \cite%
{ChangHanQiuTieYau2026}.

\subsection{Exact K\"ahler manifolds and contactization}

\begin{proposition}[Contactization of an exact K\"ahler manifold]
\label{survey:contactization} Let $(B,J_B,h)$ be a K\"ahler manifold with $%
d\beta=2\omega_h$ for a smooth real one-form $\beta$. On $M=B\times\mathbb{R}%
_v$, put 
\begin{equation*}
\eta=dv+\beta,\qquad \xi=\partial_v,\qquad g=h+\eta^2,
\end{equation*}
and lift $J_B$ horizontally to $D=\ker\eta$, with $J\xi=0$. Then these
tensors define a Sasakian structure with transverse metric $h$. If $h$ is
complete, $g$ is complete. No curvature sign is required.
\end{proposition}

\begin{proof}
For a vector field $X$ on $B$, denote its horizontal lift by $\widehat
X=X-\beta(X)\partial_v$. The definitions give 
\begin{equation*}
[\widehat X,\widehat Y] =\widehat{[X,Y]}-2\omega_h(X,Y)\xi, \qquad
[\xi,\widehat X]=0.
\end{equation*}
The form $\eta$ is contact because $\omega_h$ is nondegenerate, and the
defining equations of the Reeb field hold for $\xi$. Since $d\beta$ has type 
$(1,1)$, the bracket of two lifted $(1,0)$ fields has no vertical component;
integrability on $B$ therefore gives CR integrability on $D$.

Koszul's formula gives the connection identities 
\begin{align*}
\nabla^g_{\widehat X}\widehat Y &=\widehat{\nabla^h_XY}-\omega_h(X,Y)\xi, & 
\nabla^g_{\widehat X}\xi&=\widehat{J_BX}, \\
\nabla^g_\xi\widehat X&=\widehat{J_BX}, & \nabla^g_\xi\xi&=0.
\end{align*}
Using $\nabla^hJ_B=0$ in these formulas yields $(\nabla^g_VJ)W=%
\eta(W)V-g(V,W)\xi$, the Sasakian identity \eqref{survey:sasakian}. The
transverse connection is the pullback of the base connection; its curvature
is therefore the base curvature.

For completeness, consider a finite-length curve $c(s)=(b(s),v(s))$ defined
up to a finite endpoint. Its speed satisfies 
\begin{equation*}
|b^{\prime }|_h\leq |c^{\prime }|_g, \qquad |v^{\prime }+\beta(b^{\prime
})|\leq |c^{\prime }|_g.
\end{equation*}
The base curve has finite length and hence a limit in the complete metric $h$%
. Its image near the endpoint lies in a compact set $K$, where $%
|\beta|_h\leq C_K$. Thus 
\begin{equation*}
|v^{\prime }|\leq (1+C_K)|c^{\prime }|_g,
\end{equation*}
so $v$ has a finite limit as well. There is no finite-length escape in $M$,
which proves completeness. A global growth bound on $\beta$ is unnecessary.
\end{proof}

The principal $\mathbb{R}$-bundle in Reeb development has exactly this form.
Conversely, every exact K\"ahler metric can be placed in the Sasakian
setting by the proposition. The real fiber adds no homotopy: $B\times\mathbb{%
R}$ has the homotopy type of $B$. If $B$ is complete, simply connected,
noncompact, and positively curved in the bisectional sense, the
contactization satisfies the hypotheses of Theorem~\ref%
{survey:main-development}, and its quotient is already $B$. Applying the
quotient-flow and coordinate construction to this known base proves Theorem~%
\ref{survey:main-kahler}. The argument uses the constructed coordinates.

\subsection{A global primitive becomes a graph potential}

\begin{proposition}[Strict graph reconstruction]
\label{survey:reconstruction} Let a Sasakian manifold have a free proper
original Reeb action with K\"ahler quotient $B$. Then $B$ is biholomorphic
to $\mathbb{C}^n$ if and only if the original structure has a global strict
graph presentation 
\begin{equation*}
\eta=dt+2d^c\Phi,\qquad g=h_\Phi+(dt+2d^c\Phi)^2,\qquad
dd^c\Phi=\omega_{h_\Phi}>0
\end{equation*}
on $\mathbb{C}^n\times\mathbb{R}$, with its horizontally lifted CR
structure. If the original metric is complete, the base metric in this
presentation is complete. No curvature sign is needed for the equivalence.
\end{proposition}

\begin{proof}
A principal $\R$-bundle is trivial, so choose a section and write $%
\eta=dv+\beta$, $d\beta=2\omega_h$. Suppose first that $B\cong\C^n$, and
transport $h$ and $\beta$ by this biholomorphism. The $(0,2)$ part of $%
d\beta $ vanishes, giving 
\begin{equation*}
\bar\partial\beta^{0,1}=0.
\end{equation*}
On $\C^n$ there is a smooth global function $A$ satisfying $\bar\partial
A=\beta^{0,1}$. This solvability imposes no growth condition on $\beta$. For
clarity, choose an increasing convex function $\chi$ so rapidly growing
that, with $\varphi(z)=\chi(|z|^2)$, 
\begin{equation*}
(\varphi_{j\bar k})\geq I, \qquad \int_{\C^n}|\beta^{0,1}|^2e^{-\varphi}%
\,dV<\infty.
\end{equation*}
Such a weight is chosen successively on Euclidean annuli. The complete
Euclidean weighted $L^2$ estimate for $\bar\partial$ then supplies a
distributional solution $A$; local elliptic regularity makes it smooth. This
is the standard global $\bar\partial$ argument used in \cite[Proposition~10.5%
]{ChangHanQiuTieYau2026}; see also \cite{Demailly} for the weighted theory.

Write $A=a+i\Phi$, with $a,\Phi$ real. Since $\beta$ is real, 
\begin{equation}  \label{survey:primitive-gauge}
\beta=\bar\partial A+\partial\overline A =da+i(\bar\partial-\partial)\Phi
=da+2d^c\Phi.
\end{equation}
Taking exterior derivatives gives $dd^c\Phi=\omega_h$, so $\Phi$ is strictly
plurisubharmonic. The global change of fiber coordinate $t=v+a(z)$ turns the
original tensors into 
\begin{equation*}
\eta=dt+2d^c\Phi,\qquad g=h+(dt+2d^c\Phi)^2.
\end{equation*}
Thus the entire contact primitive, including its exact part, has been
incorporated into the graph coordinates.

We check the CR embedding and its sign explicitly. The contact form is 
\begin{equation*}
\eta_\Phi=dt+i\sum_j (\Phi_{\bar j}\,d\bar z_j-\Phi_j\,dz_j).
\end{equation*}
Its horizontal $(1,0)$ fields are 
\begin{equation*}
L_j=\partial_{z_j}+i\Phi_j\partial_t, \qquad [L_j,L_k]=0, \qquad [L_j,%
\overline{L_k}]=-2i\Phi_{j\bar k}\partial_t.
\end{equation*}
Consequently $-\frac i2d\eta_\Phi(L_j,\overline{L_k}) =\Phi_{j\bar k}>0$ as
a Hermitian matrix. The map 
\begin{equation}  \label{survey:graph-map}
F:\C^n\times\R\longrightarrow\Sigma_\Phi, \qquad F(z,t)=(z,t+i\Phi(z))
\end{equation}
is a diffeomorphism onto the graph. For $\rho(z,w)=\func{Im}w-\Phi(z)$, 
\begin{equation*}
F^*(-2d^c\rho)=dt+2d^c\Phi, \qquad dF(L_j)=\partial_{z_j}+2i\Phi_j\partial_w.
\end{equation*}
The latter fields have ambient type $(1,0)$ and annihilate $\rho$, so $F$ is
a strict CR identification. The metric on the graph is the transported
original Sasakian metric.

Conversely, a strict pseudohermitian identification preserves the equations
characterizing the Reeb field, and therefore preserves that field. On this
graph the field is $\partial_t$. The map descends to a diffeomorphism $B\to\C%
^n$ intertwining their complex structures, hence to a biholomorphism.
Completeness of the quotient metric follows from horizontal lifting of
geodesics as in the development proof.
\end{proof}

\begin{remark}
In these conventions, 
\begin{equation*}
\omega _{h_{\Phi }}=i\sum_{j,k}\Phi _{j\bar{k}}\,dz_{j}\wedge d\bar{z}%
_{k},\qquad h_{\Phi }=2\func{Re}\sum_{j,k}\Phi _{j\bar{k}}\,dz_{j}\otimes d%
\bar{z}_{k}.
\end{equation*}%
The potential records the complete original base metric. It is not required
to be quadratic. If two potentials give the same form, their difference is
pluriharmonic. On $\mathbb{C}^{n}$ it has the form $\Phi ^{\prime }-\Phi =%
\func{Re}f$, with $f=p+iq$ entire holomorphic. Since $2d^{c}p=dq$, the
change $t^{\prime }=t-q$ gives 
\begin{equation*}
dt^{\prime }+2d^{c}\Phi ^{\prime }=dt+2d^{c}\Phi .
\end{equation*}%
This freedom changes the presentation of the primitive but not its curvature 
$dd^{c}\Phi $. The standard Heisenberg presentation corresponds, with our
normalization, to $\Phi _{0}=|z|^{2}/2$, whose transverse metric is
Euclidean. A strict identification with this model would preserve transverse
curvature. Ordinary CR equivalence allows a change of contact form, so
nonflatness of $h_{\Phi }$ does not by itself decide CR equivalence with the
Heisenberg group; Theorem~\ref{survey:main-graph} makes no assertion on this
point and gives no global estimate for the pure covariant Hessian $|\nabla
^{2,0}\Phi |_{h_{\Phi }}$ \cite[Remark following Proposition~10.5]%
{ChangHanQiuTieYau2026}.
\end{remark}

\begin{proof}[Completion of the proof of Theorem~\protect\ref%
{survey:main-graph}]
Theorem~\ref{survey:main-development} constructs the complete exact K\"ahler
base and the global primitive. The coordinate reconstruction in Theorem~\ref%
{coord:theorem} identifies that base with $\C^n$. Proposition~\ref%
{survey:reconstruction} then gives Theorem~\ref{survey:main-graph},
preserving the original contact form, Reeb field, CR structure, and metric.
\end{proof}

\end{document}